\documentclass{article}

\usepackage{amsfonts,amssymb, latexsym, amsmath, amsthm,mathrsfs, verbatim,geometry}
\usepackage{slashed}
\usepackage{amsfonts}
\usepackage{url,color}
\usepackage{enumerate}
\usepackage{esint}
\usepackage{pifont}
\usepackage{upgreek}
\usepackage{times}
\usepackage{calligra}
\usepackage{graphicx}
\usepackage{caption}
\usepackage{amscd}
\usepackage{amsthm}
\usepackage{amsmath,bm}
\usepackage{amssymb}
\usepackage{comment}
\usepackage{tikz}
\usepackage[utf8]{inputenc}
\usepackage{gensymb}
\usepackage{pifont}
\usepackage{autobreak}
\usepackage{color}
\usepackage{verbatim}
\usepackage{systeme}
\usepackage[font=scriptsize]{caption}
\usepackage[ngerman, english]{babel}
\usepackage[title,toc,page]{appendix}
\usepackage{subfig}
\usepackage{tikz}
\usetikzlibrary{calc}
\usetikzlibrary{calc}
\usetikzlibrary{arrows.meta}
\usetikzlibrary{hobby}
\usepackage{tkz-euclide}
\usepackage{bbm}
\usetikzlibrary{decorations.markings}
\usetikzlibrary{arrows.meta,decorations.markings}

\newcommand{\ga}{\gamma}
\newcommand{\la}{\lambda}

\newcommand{\al}{\alpha}
\newcommand{\pa}{\partial}
\newcommand{\sgn}{\text{sgn}}
\newcommand{\ma}{\text{Ma}}
\newcommand{\z}{\mathtt z}
\newcommand{\w}{\mathtt w}

\newcommand{\smallc}{c_0}
\newcommand{\largerc}{\mathfrak C}

\def\be{\begin{equation}}
\def\ee{\end{equation}}
\def\beqa{\begin{equation}\begin{aligned}}
\def\eeqa{\end{aligned}\end{equation}}

\numberwithin{equation}{section}

\usepackage{listings}

\allowdisplaybreaks

\usepackage{hyperref}
\hypersetup{
    colorlinks,
    citecolor=red,
    filecolor=green,
    linkcolor=blue,
    urlcolor=black
}
\definecolor{backcolour}{rgb}{0.95,0.95,0.92}
\lstdefinestyle{mystyle}{
    backgroundcolor=\color{backcolour},   
}

\usepackage{tabularx}
\usepackage{multirow}
\usepackage{blindtext} 
\usepackage{charter} 
\usepackage{microtype} 
\usepackage[english, ngerman]{babel} 
\usepackage{amsthm, amsmath, amssymb} 
\usepackage{float} 
\usepackage{graphicx, multicol} 
\usepackage{xcolor} 
\usepackage{marvosym, wasysym} 
\usepackage{rotating} 
\usepackage{censor} 
\usepackage{pseudocode} 
\usepackage{booktabs} 
\usepackage{csquotes} 
\newtheorem{theorem}{Theorem}[section]
\newtheorem{corollary}{Corollary}[theorem]
\newtheorem{lemma}[theorem]{Lemma}
\newtheorem{remark}[theorem]{Remark}

\newtheorem{proposition}[theorem]{Proposition}

\title{Local universality and regularity loss of smooth local vacuum solutions to 1D compressible Euler equations}

\author{Juhi Jang\thanks{Department of Mathematics, University of Southern California, Los Angeles, CA 90089, USA, and Korea Institute for Advanced Study, Seoul, Korea.  Email: juhijang@usc.edu.}, \ Jiaqi Liu\thanks{Department of Mathematics, University of Michigan, Ann Arbor, MI 48109, USA, Email: jiaqliu@umich.edu}, \ and \ Nader Masmoudi\thanks{ NYUAD Research Institute, New York University Abu Dhabi, Abu Dhabi, UAE,
and Courant Institute of Mathematical Sciences, New York University, 251 Mercer St, New York,
NY 10012, USA, Email: nm30@nyu.edu}}

\date{}
\begin{document}

\maketitle

\vspace{-6mm}
\begin{center}
{\textit{Dedicated to Professor Yan Guo on the Occasion of His 60th Birthday}}
\end{center}

\vspace{1mm}

\begin{abstract}
We study initially smooth vacuum solutions to the one-dimensional compressible Euler equations in local characteristic domains, under the assumption that the initial Mach number is less than $\frac{2}{\gamma-1}$. We show that the Taylor coefficients of the initial data near a stationary vacuum boundary determine the first gradient singularity and select its asymptotic self-similar profile. In particular, the smooth self-similar Burgers profiles emerge as universal asymptotic profiles for the first Riemann invariant, establishing the local universality of the self-similar vacuum solutions constructed in \cite{JLN2025}. Solutions initially in $C^{n+1}$ undergo a finite-time transition to $C^{1/n}$ regularity for $n\in \mathbb N_{\ge 2}$. We also show that the second Riemann invariant develops a weaker singularity, retaining higher H\"{o}lder regularity when its initial boundary derivative is nonzero. The proof is based on the study of the evolution of Taylor coefficients and a detailed analysis of two characteristics up to the first blowup time.

\end{abstract}

\section{Introduction}

We study smooth vacuum solutions to one-dimensional polytropic compressible Euler equations: 
\be\label{Euler}
\rho_t+ (\rho u)_x =0, \quad (\rho u)_t+ (\rho u^2 +p)_x = 0, 
\ee where 
\be\label{pressure}
p=\frac{\gamma-1}{\gamma} \rho^\gamma,\quad  1<\gamma< 3. 
\ee 
Here $\rho:(0,T)\times \Omega \to \mathbb R_{\ge0}$, $u:(0,T)\times \Omega \to \mathbb R$, $p:(0,T)\times \Omega \to \mathbb R_{\ge0}$ represent the density, velocity, and pressure of the gas. At time $t$, the gas occupies the region $\Omega(t)=(b(t),\infty)$, whose left boundary satisfies the kinematic condition $\dot b(t)=u(t,b(t))$. We take $b(0)=0$ and assume that $\rho(0,0)=u(0,0)=0$.
As shown in Lemma  \ref{boundary}, these initial conditions ensure that the vacuum boundary remains stationary for as long as the solution is classical. Thus, $\Omega(t)=(0,\infty)$, and the solutions under consideration satisfy
\be\label{BC1}
\rho (t,x) >0 \ \text{ for } \ x\in \Omega  \quad \rho (t, 0)=0, \quad u (t,0)=0. 
\ee

It is well-known that the Euler equations \eqref{Euler}-\eqref{pressure} are diagonalizable. Defining Riemann invariants by  
\be\label{RI}
	z = u -\frac{2}{\gamma-1} c,  \quad w = u +\frac{2}{\gamma-1} c 
\ee where $c= \sqrt{\frac{dp}{d\rho}} =\sqrt{\gamma-1} \rho^{\frac{\gamma-1}{2}} $ is the speed of the sound, it is  easy to check that the Riemann invariants $(z,w)$ satisfy nonlinear transport equations
\be\label{EE z w}
	\begin{aligned}
		\partial_t z+\la_1\partial_x z &= 0,\\
		\partial_t w +\la_2 \partial_x w &=0, 
 	\end{aligned}
\ee
where two characteristic speeds $\la_1$, $\la_2$ are given by 
\beqa\label{characteristic speeds}
	\la_1 = u -c =\frac{\ga+1}{4} z + \frac{3-\ga}{4} w, \\
	 \la_2 = u +c= \frac{3-\ga}{4} z + \frac{\ga+1}{4} w.
\eeqa
The boundary conditions \eqref{BC1} take the following form: for each $t\in (0,T)$  
\be\label{BC11}
w (t,x) > z(t,x) \ \text{ for } \ x\in \Omega  \quad z (t, 0)=0, \quad w (t,0)=0. 
\ee
We will work with the system \eqref{EE z w}-\eqref{BC11} to study gradient blowups of smooth solutions at the vacuum boundary $x=0$ and asymptotic behavior of solutions near the blowup. 

One illuminating example is a simple wave solution for which $w=0$ and $z$ solves the Burgers equation 
\be\label{E:Burgers}
\partial_t z + \tfrac{\gamma+1}{4} z \partial_x z =0 \  \text{ with } \  z\big|_{x>0}<0 \text{ and } z\big|_{x=0}=0
\ee
where we may take $\Omega = (0,\infty)$. As shown in \cite{CGN18,JLN2025}, for each $\mu\in (0,1)$, there exist self-similar Burgers profiles $\bar z_{\mu}$ such that 
\be\label{E:BurgersSS}
z(t,x) = \frac{\theta}{\mu} (T-t)^{\frac{1}{\mu}-1} \bar z_{\mu}(\frac{x}{ \theta (T-t)^{\frac1\mu}})
\ee
solves \eqref{E:Burgers} for $t\in (0,T)$ where $T\in \mathbb R_{>0}$ and $\theta\in \mathbb R_{>0}$ reflect the symmetry of time translation and scaling symmetry. 
If $\frac{1}{1-\mu} \in \mathbb N_{\ge 2}$, the self-similar solution $\bar z_\mu$ is indeed $C^\infty(0,\infty)$. From the asymptotic behavior of $\bar z_\mu$ (cf. Proposition \ref{prop bar z}), it is easy to see that the initial smoothness for $z$ of \eqref{E:BurgersSS} transitions to H\"{o}lder continuity $z(t,x) \sim x^{1-\mu}$ as $t\to T^{-}$, which results in the gradient blowup of $z$. Remarkably, those self-similar solutions can continue past the first blowup time as weak solutions to the Euler equations with emergent moving boundary, the so-called waiting time solutions \cite{JLN2025}. The moving boundary satisfies the well-known physical vacuum boundary condition for which the squared sound speed behaves like a distance function towards the boundary. The physical vacuum arises  in various contexts ranging from gas dynamics to astrophysics when studying the dynamics of isolated compactly supported bodies \cite{CoSh2012, Jang2014, JM, LXZ,LY1}. We refer to  \cite{CoSh2012, GHJ2021a, HaJa2018-1, HaJa2016-2, HaJa2017,  IfTa2020, JaMa2009, JaMa2015} for recent progresses on the local and global behavior of solutions for the physical vacuum free boundary problems. We also mention the work \cite{Jenssen}, which showed that certain self-similar solutions to \eqref{Euler} exhibit immediate motion of the vacuum boundary, even when the initial boundary velocity vanishes, while others retain a stationary vacuum boundary at $x=0$. 

Very recently in \cite{JLN2026}, the authors have established nonlinear   stability  of Burgers self-similar solutions \eqref{E:BurgersSS} to compressible Euler equations  \eqref{EE z w}-\eqref{BC11} with nontrivial $w$  near the boundary, and thereby constructing  a large class of solutions to \eqref{EE z w}-\eqref{BC11} that are initially regular and square-integrable, and which, in finite time, transition to $C^{1-\mu}$ regularity for $\mu \in [1/2,1)$ near the boundary, leading to the gradient blowup at the boundary. Nonlinear stability of \cite{JLN2026} is a finite co-dimensional one, where the perturbations honor the defining feature of underlying self-similar solutions \eqref{E:BurgersSS} and the proof is based  on the modulation analysis and energy methods. 
Using characteristic methods and $L^p$ based energy estimates, \cite{NRSV24} established the stable formation of $C^{1-\mu}$  Burgers-type cusp singularities for $\mu\in (0,1/2]$ from non-vacuum initial data in suitable lower-regularity classes in the one-dimensional nonisentropic compressible Euler equations; subsequently, using characteristic flow maps and weighted energy estimates, \cite{NealShkollerVicol25} constructed an infinite hierarchy of H\"{o}lder cusp singularities with exponents $1/(2n+1)$, $n\in \mathbb N$, arising from smooth non-vacuum initial data, and established their finite-codimensional stability. Beyond the Euler system, self-similar Burgers solutions have served as reference profiles in the study of singularity formation for Burgers' equation with transverse viscosity \cite{CGN18} and for fractional KdV and fractional Burgers' equations \cite{OhPasqualotto24}.

The goal of this paper is to investigate universality of the Burgers self-similar solutions  \eqref{E:BurgersSS} in the context of loss of regularity of smooth vacuum solutions to compressible Euler equations \eqref{EE z w}-\eqref{BC11} near the boundary. We mention that for the Burgers equation in the absence of boundary, the emergence of the Burgers self-similar shock profile for $\mu = \frac{2k}{2k+1}$, $k\in \mathbb N$ was proved in \cite{CGN18, EF00} as the asymptotic profile near the pre-shock. In there, the Taylor coefficients of initial data completely determine the specific self-similar profile, thereby showing universality of Burgers self-similar solutions.  Inspired by \cite{CGN18}, we consider initially smooth vacuum solutions to \eqref{EE z w}-\eqref{BC11} near the boundary such that $z(0,x), w(0,x) \in C^{\infty}(0,p_0)$ for some  $p_0>0$, and they satisfy \eqref{BC11} at $t=0$. In particular, we assume the initial data admit the following Taylor expansion near $x=0$ up to arbitrary order: for $x\in (0,p_0)$, 
\beqa\label{profileID}
     z(0,x) &= \z_1(0)x+\z_2(0)x^2+\cdots+\z_m(0)x^m+O(x^{m+1}) ,\\
     w(0,x) &= \w_1(0)x+\w_2(0)x^2+\cdots+\w_m(0)x^m+O(x^{m+1}). 
\eeqa
Unique smooth solutions to \eqref{EE z w} can be obtained by the method of characteristics at least for a short time, while the problem is also locally well-posed in Sobolev spaces  \cite{JM,LY}. In particular, as long as solutions are smooth, one might expect 
\beqa\label{profile}
     z(t,x) &= \z_1(t)x+\z_2(t)x^2+\cdots+\z_m(t)x^m+O(x^{m+1}) ,\\
     w(t,x) &= \w_1(t)x+\w_2(t)x^2+\cdots+\w_m(t)x^m+O(x^{m+1}), 
\eeqa
for sufficiently small $x$. Of course, for initial data prone to the gradient catastrophe (cf. \cite{JLN2026}), the expansion \eqref{profile} will not be valid in full neighborhoods of the singular point; the coefficients $\z_i(t)$, $\w_i(t)$'s will blow up, while for other initial data, the regularity and the expansion may persist. 
To distinguish different behaviors near the boundary, we introduce the Mach number (cf. \cite{Jenssen}), 
the ratio between the fluid velocity and the sound speed at the boundary, as 
\be\label{def: mach number}
    \text{Ma}(t) = \frac{u_1(t)}{c_1(t)} = \frac{2}{\ga-1}\frac{\w_1(t)+\z_1(t)}{\w_1(t)-\z_1(t)}. 
\ee
We note that the self-similar solutions of the form \eqref{E:BurgersSS} have the Mach number $-\frac{2}{\gamma-1}$ since $w\equiv 0$, and that the Euler solutions perturbed around the Burgers self-similar profiles  constructed in \cite{JLN2026} have also the Mach number $-\frac{2}{\gamma-1}$, although $w$ in \cite{JLN2026} does not necessarily vanish but the slope near the boundary $\w_1$ is taken to be zero.

In this work, we consider the initial Mach number to range over $(-\infty, \frac{2}{\gamma-1})$\footnote{Note that under the assumption $\w_1(0)-\z_1(0)>0$, this Mach-number threshold is equivalent to the negativity of the first boundary Taylor coefficient $z_1(0)$, which drives the finite-time gradient blowup.}, and show that Taylor coefficients of initial data $\z_i(0)$, $\w_i(0)$ in \eqref{profileID} determine the asymptotic profiles near the first blowup point in the local characteristic domains. In particular, the smooth self-similar Burgers profile $\bar z_{\mu}$ given in \eqref{E:BurgersSS} emerges as the asymptotic profile for $z(t,x)$, with $\mu= 1- \frac{1}{n}$, $n\in \mathbb N_{\ge 2}$ selected by the initial data. This exponent $\mu$ also determines the spatial regularity of both Riemann invariants at the blowup time, although the regularity losses differ. Indeed, at the blowup time, $z$ has the leading order behavior proportional to $x^{1-\mu}$, whereas, when $\w_1\neq 0$,  $w$ has the leading order behavior proportional to $x^{1-\al\mu}$. Since $\al = \frac{3-\ga}{\ga+1}\in(0,1)$ for $\ga\in(1,3)$, $w$ retains a higher degree of spatial regularity than $z$ at the blowup point. We note that  unlike the interior gradient catastrophes, where the monotonicity of the characteristic flow typically restricts the degeneracy to odd orders, the vacuum-boundary singularities studied here arise from one-sided characteristic degeneracy, allowing all integer orders of degeneracy and leading to a different hierarchy of H\"{o}lder exponents.

To explain how the initial data select the profile, we begin with the first-order Taylor coefficients $\z_1(t)$ and $\w_1(t)$, whose evolution uniquely determines the boudary blowup time $t_b$. 
The ODE systems for the higher order coefficients $(\z_i(t),\w_i(t))$ then yield the cancellation conditions 
$$\z_i(0) -\mathtt q_i = 0, \quad (2\leq i\leq n-1),\qquad \z_n(0)>\mathtt q_n, $$ where each $\mathtt q_i$ is defined in Lemma \ref{lemma: 1st n}. These conditions imply that
\[
    \pa_p^i\eta(t_b,0)=0 \quad (1\leq i\leq n-1),\qquad \pa_p^n\eta(t_b,0)>0.
\]
The first nonvanishing term in the characteristic expansion at blowup determines the self-similar scaling. We analyze a coupled system for the weighted characteristic Jacobians in renormalized variables to control both Riemann invariants and obtain a Taylor expansion of the 1-characteristic flow with a remainder estimate that is uniform up to the blowup time. Under the corresponding rescaling, this expansion establishes convergence to the exact self-similar profile $\bar z_\mu$, relating the universal local behavior of the singularity to the order of degeneracy of the characteristic flow.

The rest of the paper proceeds as follows. In Section \ref{section 2}, we analyze the evolution of the Taylor coefficients near the vacuum boundary and identify the cancellation conditions that determine the singularity scaling. In Section \ref{section 3}, we introduce the two characteristic flows, establish their basic properties, and state our main result (cf. Theorem \ref{main thm}). In Section \ref{sec 4}, we study the Taylor coefficients of the first characteristic flow and derive their asymptotic behavior. In Section \ref{sec5}, we establish estimates for the weighted characteristic Jacobians, determine the location and time of the first gradient singularity, and obtain uniform remainder estimates for the characteristic expansion. Finally, in Section \ref{sec6}, we establish the asymptotic behavior of both Riemann invariants and prove asymptotic convergence to the universal Burgers self-similar profile.

\section{Analysis of Taylor coefficients} \label{section 2}

In this section, we analyze the evolution of the coefficients $\z_i(t),\w_i(t)$ of the expansion ansatz \eqref{profile} with given initial expansion \eqref{profileID}. In particular, we show that given 
\eqref{profile}, if $\ma(0)<\frac{2}{\ga-1}$, then the singularity occurs in finite time and hence the expansion \eqref{profile} would break down near the singular point (cf. Remark \ref{Remark2.8}). While  \eqref{profile}  may not be valid in a full neighborhood of the singular point, understanding the behavior of the coefficients $\z_i(t),\w_i(t)$ will play an important role in studying the deformation of characteristics in the following sections. We begin with  $\z_1,\w_1$, which will determine the boundary blowup time. 

\subsection{Behavior of $(\z_1,\w_1)$ and blowup time}

First of all, we plug \eqref{profile} into \eqref{EE z w} to obtain
\be
    \begin{cases}
        \pa_t \z_1(t) x + (\frac{\ga+1}{4}\z_1(t)+ \frac{3-\ga}{4}\w_1(t))\z_1(t) x + O(x^2) = 0,\\
        \pa_t \w_1(t) x + (\frac{\ga+1}{4}\w_1(t)+ \frac{3-\ga}{4}\z_1(t))\w_1(t) x + O(x^2) = 0.
    \end{cases}
\ee
Hence, in order for the ansatz \eqref{profile} to be solution of \eqref{EE z w}, we should have $(\z_1(t),\w_1(t))$ satisfy the ode system:
\be\label{ode of z1w1}
    \begin{cases}
        \pa_t \z_1(t)  + (\frac{\ga+1}{4}\z_1(t)+ \frac{3-\ga}{4}\w_1(t))\z_1(t)  = 0,\\
        \pa_t \w_1(t)  + (\frac{\ga+1}{4}\w_1(t)+ \frac{3-\ga}{4}\z_1(t))\w_1(t)  = 0.
    \end{cases}
\ee
Notice that $$\ma(0)<\frac{2}{\ga-1} \Longleftrightarrow \z_1(0)<0.$$ Together with the requirement of positive sound speed, we would like to consider the initial data in this section to satisfy
    \be\label{IC z1w1}
        \z_1(0)<0 \text{ and } \z_1(0)<\w_1(0).
    \ee

Regardless of the existence of the ansatz \eqref{profile}, an analysis of the ODE system \eqref{ode of z1w1} with initial data \eqref{IC z1w1} alone yields the following result:
\begin{lemma}\label{conserved H}
    Let $\ga \in (1,3)$. Let $(\z_1(t),\w_1(t))$ be the solution to the ODE system \eqref{ode of z1w1} with initial data satisfying \eqref{IC z1w1}.
    Then, the quantity
    \be
        H(\z_1,\w_1)
    := \frac{|\z_1\w_1|^{\gamma+1}}{(\w_1-\z_1)^4}
    \ee
    is conserved.
\end{lemma}

\begin{proof}
Since $(0,0)$ is a solution to the system \eqref{ode of z1w1}, nontrivial initial data would never reach $(0,0)$ by using Picard-Lindelöf Theorem. 
We first consider the case $\w_1(0)=0$. In this case, one verifies directly that
\be\label{eq z1 w1=0}
\z_1 (t) = \frac{\z_1(0)}{1+\frac{\gamma+1}{4}\z_1(0)t} \ \text{ and }\w_1(t) \equiv 0
\ee
is a solution to \eqref{ode of z1w1}. Hence, by the Picard--Lindelöf theorem, the solution with initial data $(\z_1(0),0)$ remains on the $\z_1$-axis up to its maximal time of existence. Hence, $H(\z_1,0)\equiv 0$. This concludes the case when $\w_1(0)=0$. 
In the case of $\w_1(0)\neq 0$, by using \eqref{ode of z1w1}, direct computation gives
\begin{align*}
    \frac{d}{dt}\log H(\z_1,\w_1)
    &= (\gamma+1)\frac{\partial_t \z_1}{\z_1}
      +(\gamma+1)\frac{\partial_t \w_1}{\w_1}
      -4\frac{\partial_t \w_1-\partial_t \z_1}{\w_1-\z_1}  \\
    &= -(\gamma+1)\left(\frac{\gamma+1}{4}\z_1
        +\frac{3-\gamma}{4}\w_1\right)
       -(\gamma+1)\left(\frac{\gamma+1}{4}\w_1
        +\frac{3-\gamma}{4}\z_1\right) \\
    &\qquad
       -4\frac{
       \left(\frac{\gamma+1}{4}\z_1+\frac{3-\gamma}{4}w_1\right)\z_1
       -\left(\frac{\gamma+1}{4}\w_1+\frac{3-\gamma}{4}\z_1\right)\w_1
       }{\w_1-\z_1} =0.
\end{align*}
Therefore, $H(\z_1(t),\w_1(t))$ is constant along the solution for as long as the solution exists. 
\end{proof}

For notational convenience, we denote
\be\label{def al}
        \al = \frac{3-\ga}{\ga+1}\in(0,1)
\ee
for $\ga\in(1,3)$. 
Then, using Lemma \ref{conserved H}, we can prove the following properties of solutions $(\z_1,\w_1)$. 
\begin{lemma}\label{lemma asy z1w1}
     Let $\ga \in (1,3)$. Let $(\z_1(t),\w_1(t))$ be the solution to the ODE system \eqref{ode of z1w1} with initial data satisfying \eqref{IC z1w1}. Then, there exists a positive and finite value
     \be\label{tb}
       t_b= \begin{cases}
       -\frac{4}{\ga+1} \frac{1}{\z_1(0)}, \ \text{ when } \w_1(0)=0,\\
           \frac{2}{\ga-1} H_0^{-\frac{1}{2(\ga-1)}} \int_{0}^{r(0)} r^{\frac{3-\ga}{2(\ga-1)}}\big(1+\sgn(\w_1(0))r\big)^{-\frac{\ga+1}{\ga-1}} \ dr,  \ \text{ when } \w_1(0)\neq 0
       \end{cases} 
 \ee
 where 
 \be \label{rt}
        r(t)=-\sgn(\w_1(0))\frac{\w_1(t)}{\z_1(t)}\ \text{ and } H_0=H(\z_1(0),\w_1(0)) \geq 0
 \ee
    such that the solution satisfies
    \be\label{asy z1}
        \z_1(t)=-\frac{4}{\ga+1}(t_b-t)^{-1}-\mathtt a (t_b-t)^{-\al} + o((t_b-t)^{-\al}) \qquad \text{as}\qquad t\to t_b^-
    \ee
    with some constant $\mathtt a= \frac{\sgn(\w_1(0)) H_0^{1/(\ga+1)}}{2-\al} \frac{3-\ga}{4}(\frac{\ga+1}{4})^{-1-\al}$. 
    And, for $\w_1(0)= 0$, $\w_1(t)\equiv 0$ for $t\in[0,t_b)$. Otherwise, 
    \be\label{asy w1}
        \w_1(t) = \sgn(\w_1(0))H_0^{\frac{1}{\ga+1}}\big(-\z_1(t)\big)^{\al} (1+ o(1)), \quad\text{as}\quad t\to t_b^-.
    \ee
\end{lemma}
\begin{proof}
When $\w_1=0$, the solution is given by $(\frac{\z_1(0)}{1+\frac{\gamma+1}{4}\z_1(0)t},\,0)$ and $H_0=0$. The assertion in this case follows from \eqref{eq z1 w1=0}. 

Suppose $\w_1(0)\neq 0$, and let $[0,t_b)$ denote the maximal forward interval of existence for \eqref{ode of z1w1}. Applying Duhamel’s formula to each equation in \eqref{ode of z1w1}, we find that both components retain their initial signs. In particular, since $\z_1(0)<0$, $\z_1(t)<0$ and $\sgn(\w_1(t)) = \sgn(\w_1(0))$ for every $t\in[0,t_b)$. Therefore, $r(t)>0$ from \eqref{rt}. Differentiating this identity, we obtain
\beqa\label{eq r'(t)}
    \frac{d}{dt}r(t)
    =-\sgn(\w_1(0))\big( \frac{1}{\z_1}\frac{d\w_1}{dt}- \frac{\w_1}{\z_1^2}\frac{d\z_1}{dt}\big) 
    = -\frac{\gamma-1}{2}(\w_1(t)-\z_1(t))r(t).
\eeqa
If $\z_1(0)<0<\w_1(0)$, then $\w_1(t)-\z_1(t)>0$ throughout $[0,t_b)$, so $r'(t)<0$ by (2.11). If $\z_1(0)<\w_1(0)<0$, then $0<r(0)<1$. Since $\w_1(t)-\z_1(t)=(-\z_1(t))(1-r(t))$,  \eqref{eq r'(t)} gives $r'(t)<0$ as long as $r(t)<1$. By continuity, $r(t)\leq r(0)<1$ throughout $[0,t_b)$. Thus $r$ is strictly decreasing in both cases, and
\begin{align}\label{r(t)}
    r(t)=-\sgn(\w_1(0))\frac{\w_1(t)}{\z_1(t)}\begin{cases}
        \in (0,\infty), \qquad\text{ if } \z_1(0)< 0<\w_1(0),\\
        \in (0,1), \qquad\text{ if } \z_1(0)<\w_1(0)< 0, 
    \end{cases}\ t\in[0,t_b).
\end{align}
Since $\z_1(t)<0$ and $\w_1(t)=-\sgn(\w_1(0))r(t)\z_1(t)$, 
\begin{align}
   \frac{|\z_1\w_1|^{\gamma+1}}{(\w_1-\z_1)^4}=H_0
   &\Longleftrightarrow
    \z_1(t) = - H_0^{\frac{1}{2(\ga-1)}}  \frac{\big(1+\sgn(\w_1(0))r\big)^{\frac{2}{\ga-1}}}{r^{\frac{\gamma+1}{2(\ga-1)}}} .\label{eq r=r(z1)}
\end{align}
Substituting this identity into \eqref{eq r'(t)}, we obtain
\[
\frac{dr(t)}{dt} = -\frac{\ga-1}{2} H_0^{\frac{1}{2(\ga-1)}} r(t)^{-\frac{3-\ga}{2(\ga-1)}} \left(1+\sgn(\w_1(0))r(t)\right)^{\frac{\ga+1}{\ga-1}}.
\]
By \eqref{r(t)} and the monotonicity of $r$, $1+\sgn(\w_1(0))r(t)\geq \min\{1, 1+ \sgn(\w_1(0))r(0)\}>0$. Separating variables gives
\[
    t=\frac{2}{\gamma-1}H_0^{-\frac{1}{2(\gamma-1)}}
    \int_{r(t)}^{r(0)}
    r^{\frac{3-\gamma}{2(\gamma-1)}}
    (1+\sgn(\w_1(0))r)^{-\frac{\gamma+1}{\gamma-1}}\,dr.
\]
Since $\frac{3-\gamma}{2(\gamma-1)}>-1$, the integral remains finite when $r(t)$ is replaced by zero. Hence $t_b<\infty$. If $r(t)$ had a positive limit as $t\to t_b$, then \eqref{eq r=r(z1)} and the definition of $r$ would imply that both $\z_1$ and $\w_1$ remain bounded, contradicting the maximality of $t_b$. Thus $r(t)\to0$ as $t\to t_b$ and the second identity in \eqref{tb} holds. It follows from \eqref{eq r=r(z1)} that $\z_1(t)\to-\infty$ as $t\uparrow t_b$. Moreover, the conservation law yields
    \[ 
    (\frac{\sgn(\w_1(0)) \w_1}{-\z_1})^{\gamma+1} \sim (-\z_1)^{2-2\gamma} \Longrightarrow \w_1 \sim \sgn(\w_1(0)) H_0^{\frac{1}{\gamma+1}}(-\z_1)^\al.\]
To determine the blowup rate of $\z_1$, we rewrite the first equation
in \eqref{ode of z1w1} as
 \be\label{eq: ode of z1 with r}
 \pa_t \z_1  + \frac{\ga+1}{4}\big(1-\sgn(\w_1(0))\al r(t)\big)\z_1^2  = 0.
 \ee
 Since $\z_1\to -\infty$ and $r(t)\to 0$ as $t \to t_b^-$ , for $t$ is closed to $t_b$, $\frac{\ga+1}{4}(1-\sgn(\w_1(0))\al r(t))$ is bounded below by a positive constant for $t$ sufficiently close to $t_b$. Solving the ODE in this regime, we obtain
\begin{align*}
    \frac{1}{\z_1(t)} =  \frac{\ga+1}{4}(t-t_b) + \sgn(\w_1(0)) \frac{3-\ga}{4}\int_{t}^{t_b} r(s)\ ds.
\end{align*}
Moreover, $r(t_b)=0$ imply that $\frac{1}{\z_1(t)} \sim \frac{\ga+1}{4}(t-t_b)$. Therefore, by using \eqref{eq r=r(z1)}, we finally obtain 
\[
    \sgn(\w_1(0)) \frac{3-\ga}{4}\int_{t}^{t_b} r(s)\ ds = \tilde{\mathtt a} (t_b-t)^{2-\al} + o((t_b-t)^{2-\al})
\]
with $\tilde{\mathtt a}=\frac{\sgn(\w_1(0)) H_0^{1/(\ga+1)}}{2-\al} \frac{3-\ga}{4}(\frac{\ga+1}{4})^{1-\al}$. This completes the proof. 
\end{proof}

\begin{remark}\label{asy 3.15}
   Since
 $
    H_0^{\frac{1}{\ga+1}}
    = \frac{|\z_1(0)\w_1(0)|}
    {(\w_1(0)-\z_1(0))^{\frac{4}{\ga+1}}}
    = |\w_1(0)||\z_1(0)|^{-\al}\left(1+\frac{\w_1(0)}{-\z_1(0)}\right)^{-\frac{4}{\ga+1}},
$
 as $t\to t_b^-$,
\beqa
    \z_1(t)
    = -\frac{4}{\ga+1}(t_b-t)^{-1}
    +  O\!\left(
        \w_1(0)(t_b-t)^{-\al}
    \right),\ 
    \w_1(t)
    =  O\!\left(
        \w_1(0)(t_b-t)^{-\al}
    \right).
\eeqa
\end{remark}

\begin{corollary}
    Let $\ga\in (1,3)$. Consider a solution $(z,w)$ to the system \eqref{EE z w} with the vacuum boundary condition \eqref{BC1}, of the form \eqref{profile}. Assume  that $\big(z_1(0), w_1(0)\big)$ satisfies \eqref{IC z1w1}. Then the Mach number, defined in \eqref{def: mach number}, satisfies 
    \[
        \ma(t) \to -\frac{2}{\ga-1} \qquad \text{ as }t\to t_b^-.
    \]
\end{corollary}

\subsection{Behavior of $(\z_m,\w_m)_{m\geq 2}$ and polynomial $\mathtt q_n$}
We now derive the system satisfied by $(\z_m,\w_m)_{m\geq 2}$. Applying $\pa_x^m$ to \eqref{EE z w}, substituting the ansatz \eqref{profile}, and evaluating at $x=0$, we obtain
\begin{equation}\label{eq znwn}
    \begin{cases}
        \pa_t \z_m + \left(\frac{\ga+1}{4} \z_1+m A_1\right) \z_m + \frac{3-\ga}{4}\z_1 \w_m &= -\sum_{i=2}^{m-1} (m+1-i) A_i\z_{m+1-i}=: \mathcal F_{\z}^{m-1},\\
        \pa_t \w_m + \left(\frac{\ga+1}{4} \w_1+mB_1\right) \w_m + \frac{3-\ga}{4}\w_1 \z_m &= -\sum_{i=2}^{m-1} (m+1-i) B_i\w_{m+1-i}=: \mathcal F_{\w}^{m-1}
    \end{cases}
\end{equation}
where
\[
    A_i(t) = \frac{\ga+1}{4}\z_i(t) + \frac{3-\ga}{4}\w_i(t)\quad\text{ and }\quad B_i(t) = \frac{\ga+1}{4}\w_i(t) + \frac{3-\ga}{4}\z_i(t).
\]
And, when $m=2$, both $\mathcal F_{\z}^{m-1}$ and $\mathcal F_{\w}^{m-1}$ are zero. 
The following lemma holds for $(\z_m,\w_m)_{m\geq 2}$:
\begin{lemma}\label{lemma: 1st n}
Let $\gamma\in(1,3)$ and $(\z_1(0),\w_1(0))$ satisfies \eqref{IC z1w1}. For each $m\geq 2$, let $(\z_m,\w_m)$ solve the ODE system \eqref{eq znwn}, with $(\z_1,\w_1)$ given by Lemma \ref{lemma asy z1w1}. Suppose that $n\geq 2$ is the first index for which
\be\label{zn neq qn}
    \z_n(0)\neq \mathtt q_n,
\ee
where $\mathtt q_n:=\mathtt q_n\big(\w_2(0),\dots,\w_n(0);r(0),t_b\big)$\footnote{Here the  dependence on $ \sgn(\w_1(0))$ is suppressed in the notation.}
is defined by \eqref{qn w1=0} if $\w_1(0)=0$ and by \eqref{qn} if $\w_1(0)\neq 0$.  
Then, when $t$ is close to $t_b$,
\[
    \z_n(t)= (\z_n(0)-\mathtt q_n)\mathcal K(t_b-t)^{-(n+1)}+O(\w_1(0)(t_b-t)^{-n-\al}) + O((t_b-t)^{-n\al})
\]
with $\mathcal K >0$, and $\mathcal K = t_b^{n+1}$ when $\w_1(0)= 0$ and $\mathcal K$ defined in \eqref{mathcal K} when $\w_1(0)\neq 0$.
On the other hand, if
\[
    \z_i(0)=\mathtt q_i\qquad \text{ for }\qquad i\in\{2,\dots, n\},
\]
 then, when $t$ is close to $t_b$,
\[
    \z_n(t)=O((t_b-t)^{-n\al}).
\]
\end{lemma}

\begin{proof}

Since $\w_1(t)$ plays a crucial role in the analysis and $\w_1(0)=0$ implies $\w_1(t)\equiv 0$ from Lemma \ref{lemma asy z1w1}, we distinguish between the cases $\w_1(0)=0$ and $\w_1(0)\neq 0$. The proof is based on the induction, establishing simultaneously that $\z_m, \w_m = O((t_b-t)^{-m\alpha})$ whenever $\z_i (0) = \mathtt q_i$ for $2\le i\le m$.

    \noindent\underline{Case I: $\w_1(0)=0$,} we have $\w_1(t)\equiv 0$ from Lemma \ref{lemma asy z1w1}. Hence, 
   by defining $\tilde \z_m=\z_m+\frac{3-\ga}{(2m+1)\ga+1-2m}\w_m$, the system becomes 
      \be\label{ode of tilde z w}
   \pa_t \begin{pmatrix}
        \tilde \z_m \\ \w_m
    \end{pmatrix} + \frac{\ga+1}{4}\z_1 \begin{pmatrix}
        m+1& 0 \\ 0 & m\al
   \end{pmatrix}\begin{pmatrix}
        \tilde\z_m \\ \w_m
    \end{pmatrix}  =\begin{pmatrix}
        \mathcal F_{\z}^{m-1}+\frac{3-\ga}{(2m+1)\ga+1-2m}\mathcal F_{\w}^{m-1} \\ \mathcal F_{\w}^{m-1}
    \end{pmatrix} 
\ee
    where $\al$ defined in \eqref{def al} and $\z_1(t)$ is given by \eqref{eq z1 w1=0}. 
When $m=2$, we have both $\mathcal F_{\z}^{m-1}$ and $\mathcal F_{\w}^{m-1}$ are zeros. Then, by using \eqref{eq z1 w1=0}, $\eqref{ode of tilde z w}_{m=2}$ implies
\[
    \tilde \z_2(t) = \tilde \z_2(0) \frac{t_b^3}{(t_b-t)^3 } \ \text{ and }\ \w_2(t) =  \w_2(0) \frac{t_b^{2\al}}{(t_b-t)^{2\al} } 
\]
This motivates us to denote
\be
    \mathtt q_2 = -\frac{3-\ga}{5\ga-3} \w_2(0),
\ee
And,
\[
 \z_2(t)  = (\z_2(0)-\mathtt q_2) \frac{t_b^3}{(t_b-t)^3 } -\frac{3-\ga}{5\ga-3} \w_2(0) \frac{t_b^{2\al}}{(t_b-t)^{2\al} }
\]
which completes the proof of the case when $m=2$. We now assume that the statement is true for all $m=\{2,\dots, \ell-1\}$. We then want to show the statement also holds for $m=\ell$ under the condition that $\z_m(0)-\mathtt q_m(0) = 0$ for $m=\{2,\dots, \ell-1\}$. Similarly, the linear system gives the solutions
\begin{align*}
    \tilde \z_\ell(t) &=  \left(\tilde \z_\ell(0)t_b^{\ell+1} + \int_0^t (t_b-s)^{\ell+1}(\mathcal F_{\z}^{\ell-1}(s)+\frac{3-\ga}{(2\ell+1)\ga+1-2\ell}\mathcal F_{\w}^{\ell-1}(s)) \ ds\right)(t_b-t)^{-(\ell+1)}, \\ \w_\ell(t) &=  \left( \w_\ell(0)t_b^{\ell\al} + \int_0^t (t_b-s)^{\ell\al} \mathcal F_{\w}^{\ell-1}(s) \ ds\right)(t_b-t)^{-\ell\al} .
\end{align*}
From the induction assumption, we have $\mathcal F_{\z}^{\ell-1}(s)$ and $\mathcal F_{\w}^{\ell-1}(s)$ are $O((t_b-t)^{-(\ell+1)\al})$. Directly computation suggests to denote
\be\label{qn w1=0}
    \mathtt q_{\ell} = -\frac{3-\ga}{(2\ell+1)\ga+1-2\ell}\w_\ell(0) - t_b^{-(\ell+1)}\int_0^{t_b} (t_b-s)^{\ell+1}(\mathcal F_{\z}^{\ell-1}(s)+\frac{3-\ga}{(2\ell+1)\ga+1-2\ell}\mathcal F_{\w}^{\ell-1}(s))\ ds.
\ee
And
\[
 \z_\ell(t)  = t_b^{\ell+1}(\z_\ell(0)-\mathtt q_\ell)(t_b-t)^{-(\ell+1)} + O((t_b-t)^{-\ell\al}).
\]
This completes the proof in the case of $\w_1(0)=0$.

\noindent\underline{Case II: $\w_1(0)\neq 0$,} we will first solve the homogeneous case:
\beqa\label{linearied zmwm}
\pa_t \z_m + ((m+1)\frac{\ga+1}{4} \z_1+m\frac{3-\ga}{4}\w_1) \z_m + \frac{3-\ga}{4}\z_1 \w_m &=0\\
        \pa_t \w_m + ((m+1)\frac{\ga+1}{4} \w_1+m\frac{3-\ga}{4}\z_1) \w_m + \frac{3-\ga}{4}\w_1 \z_m &=0
\eeqa
By using the first equation in \eqref{linearied zmwm}, we have
\be\label{eq zm=wm}
     \w_m(t) =-\frac{4}{3-\ga}\frac{1}{\z_1(t)}\Big( \pa_t \z_m(t) +  \big( (m+1)\frac{\ga+1}{4} \z_1+m\frac{3-\ga}{4}\w_1\big) \z_m (t)\Big).
\ee
Then, plug this identity back to the second equation in \eqref{linearied zmwm}, and use \eqref{ode of z1w1} and $r:= r(t) $ defined in \eqref{r(t)}, 
we obtain a second order ode of $\z_m$:
\be\label{2nd zm}
    \pa_r^2\z_m + P_1(r)\pa_r\z_m + P_2(r)\z_m=0
\ee
where 
\begin{align*}
    P_1(r) =& \frac{-(m-1+(m+2)\al)\sigma r+m+2+(m-1)\al}{(1-\al) r(1+\sigma r)} ,\\
    P_2(r) =& \frac{m\al(m+\al)r^2-\sigma ((m+1)^2+m\al+(m^2-m-1)\al^2)r+m(m+1)\al}{(1-\al)^2 r^2(1+\sigma r)^2}.
\end{align*} 
where $\sigma = \sgn(\w_1(0))$.
From \eqref{r(t)},  $P_1$ has a simple pole at $r=0$, and $P_2$ has a second order pole at $r=0$. 
By applying the Frobenius method and computing indicial equation, the solution of \eqref{2nd zm} is given by the form: 
\be\label{ansatz zm}
    \z_m^1(t) =  r^{-\frac{m\al}{1-\al}}\sum_{i=0}^{\infty}f_i r^i 
   \ \text{ or }\ \z_m^2(t) =  r^{-\frac{m+1}{1-\al}}\sum_{i=0}^{\infty}g_i r^i 
     + M\ln r\ \z_m^1(t)
\ee
where $f_i$ and $g_i$ are constants need to be found, and $M=0$ when $\frac{m+1-m\al}{1-\al} \notin \mathbb N$. We normalize the two Frobenius solutions by choosing $f_0=g_0=1$.   
In the case of $\frac{m+1-m\al}{1-\al} = m +1+\frac{\al}{1-\al}\in \mathbb N$, directly computation shows that $g_i=0$ for $i> m+1+(2m+1)\frac{\al}{1-\al}$. It then follows that there is no logarithm correction needed. Hence $M=0$ for all $\al\in(0,1)$.
We then plug \eqref{ansatz zm} into \eqref{2nd zm} and obtain a recurrence relation for $f_i$.  
The Frobenius method \cite{Teschl} 
guarantees that the series is convergent for $r\in(0,1)$. Then, the solution of $\z_m$ is given by
\[
    \z_m(r) = R_1r^{-\frac{m+1}{1-\al}}\sum_{i=0}^{\infty}g_i r^i + R_2 r^{-\frac{m\al}{1-\al}}\sum_{i=0}^{\infty}f_i r^i
\]
where $R_1$ and $R_2$ are given by the initial data $(\z_m(0),\w_m(0))$.
Returning to \eqref{eq zm=wm}, we have $\w_m(r)= -\alpha^{-1} \big[ (1-\alpha) (1+\sigma r) r \partial_r \z_m + (m+1- m \alpha \sigma r) \z_m \big]$ and hence 
\begin{align*}
    \w_m(r)
    =& -R_1\al^{-1} r^{-\frac{m+\al}{1-\al}}\sum_{i=0}^{\infty}\left((1-\al)(i+1)g_{i+1}+\sigma ((1-\al)i-m-1-m \alpha)g_i \right)r^i \\
    &-R_2\al^{-1} r^{-\frac{m\al}{1-\al}}\sum_{i=0}^{\infty}\left((m+1-m\al+(1-\al)i)f_{i}+\sigma((1-\al)(i-1)-2m\al)f_{i-1} \right)r^i.
\end{align*}
Here we set $f_{-1}=0$. With the solution to the linearized ODE system established, we now prove the statement by induction. When $m=2$, the two sources terms are zero. Hence, the solution is given by the linear ode $\eqref{linearied zmwm}_{m=2}$. We next compute the Wronskian of $\z_2$ and $\z_2^1$, 
\[
    W(\z_2,\z_2^1) = \z_2(r) \pa_r\z_2^1(r) - \pa_r \z_2(r) \z_2^1(r).
\]
The condition $W(\z_2,\z_2^1)(r(0))=0$ motivates the definition
\[
  \mathtt q_2 =   - \frac{\al \sum_{i=0}^{\infty}f_i r(0)^i}{(3-2\al-4\al \sigma r(0))\sum_{i=0}^{\infty}f_i r(0)^i+(1-\al)r(0)(1+\sigma r(0))\sum_{i=0}^{\infty} i f_{i} r(0)^{i-1}} \w_2(0).
\]
If $\z_2(0)=\mathtt q_2$, then
$W(\z_2,\z_2^1)(r(0))=0$, and hence, by Lemma \ref{lemma asy z1w1}, $\z_2(t) =O(\z_2^1)= O(r^{\frac{-2\al}{1-\al}}) = O((t_b-t)^{-2\al})$; otherwise,  $\z_2 =O(\z_2^2)= O(r^{\frac{-3}{1-\al}}) = O((t_b-t)^{-3})$.
This completes the proof for $m=2$. Let $\ell\geq3$ and assume that the statement holds for all $2\leq m\leq\ell-1$.
We prove the statement for $m=\ell$ under the assumption that $\z_m(0)-\mathtt q_m(0) = 0$ for $m=\{2,\dots, \ell-1\}$. By the variation-of-parameters formula, the solution of the inhomogeneous second-order ODE \eqref{2nd zm} admits the representation
\be
    \z_\ell(r) = \z_\ell^2(r) \Big( 
    \frac{W(\z_\ell^1,\z_\ell)}{W(\z_\ell^1,\z_\ell^2)}(r(0))+\int_{r(0)}^{r} \frac{\z_\ell^1(\tilde r)\tilde { \mathcal F}_{z}^{\ell-1}(\tilde r)}{W(\z_\ell^1, \z_\ell^2)} \ d\tilde r\Big) + \z_\ell^1(r) \Big( \frac{W(\z_\ell,\z_\ell^2)}{W(\z_\ell^1,\z_\ell^2)}(r(0))- \int_{r(0)}^{r} \frac{\z_\ell^2(\tilde r)\tilde {\mathcal F}_{z}^{\ell-1}(\tilde r)}{W(\z_\ell^1, \z_\ell^2)} \ d\tilde r\Big)
\ee
where $W(f,g) = fg'-f'g$ is the Wronskian of $f$ and $g$ and $\tilde{\mathcal F}_{z}^{\ell-1}(r)$ is the source term which is displayed below.
The induction hypothesis then yields $\z_m,\ \w_m = O(r^{-\frac{m\al}{1-\al}})$ for $m\in\{2,\dots,\ell-1\}$ and
\[
\tilde{\mathcal F}_{z}^{\ell-1}(r) = \frac{d}{dr}\Big(\frac{dt}{dr} \mathcal F_z^{\ell-1}(r)\Big) + \frac{\big(1+(\ell-1)\al-(\ell-1+2\al)\sigma r\big) \frac{dt}{dr} \mathcal F_z^{\ell-1}(r)-\al\frac{dt}{dr}  \mathcal F_w^{\ell-1}(r)}{(1-\al) r(1+\sigma r)}   =O(r^{\frac{-\ell\al}{1-\al}-1}). 
\]
We observe that the induction assumption also implies
\[
    \int_{r(0)}^{r(t)} \frac{\z_\ell^1(r)\tilde {\mathcal F}_{z}^{\ell-1}(r)}{W(\z_\ell^1, \z_\ell^2)} \ dr = \int_{r(0)}^{r(t_b)} \frac{\z_\ell^1(r)\tilde {\mathcal F}_{z}^{\ell-1}(r)}{W(\z_\ell^1, \z_\ell^2)} \ dr - \int_{r(t)}^{r(t_b)} \frac{\z_\ell^1(r)\tilde {\mathcal F}_{z}^{\ell-1}(r)}{W(\z_\ell^1, \z_\ell^2)} \ dr
\]
where the first integral returns a constant that depends on a polynomial of $\w_2(0),\dots, \w_{\ell-1}(0)$ with the coefficients that depend on $t_b$ and $r(0)$, and the two integrals that contain the source term have the order 
\begin{align*}
     \int_{r(t)}^{r(t_b)} \frac{\z_\ell^1(r)\tilde {\mathcal F}_{z}^{\ell-1}(r)}{W(\z_\ell^1, \z_\ell^2)} \ dr 
     = O(r^{\ell+1+\frac{1}{1-\al}})\quad \text{ and }\quad
      \int_{r(0)}^{r(t)} \frac{\z_\ell^2(r)\tilde {\mathcal F}_{z}^{\ell-1}(r)}{W(\z_\ell^1, \z_\ell^2)} \ dr  
      = M(r(0))+O(r)
\end{align*}
which are all lower orders. 
Absorbing the above constant gives 
$$ \z_\ell(r)
= \left(\frac{W(\z_\ell^1,\z_\ell)}{W(\z_\ell^1,\z_\ell^2)}(r(0))+\int_{r(0)}^{0} \frac{\z_\ell^1(r)\tilde {\mathcal F}_{z}^{\ell-1}(r)}{W(\z_\ell^1, \z_\ell^2)} \ dr  \right) \z_\ell^2(r)+ M_\ell \z_\ell^1(r)
+O(r^{1-\frac{\ell\alpha}{1-\alpha}})$$
for some constant 
$M_\ell$. 
We note that $\z_\ell (0)$ appears only in the first term of the coefficient of $ \z_\ell^2(r)$ and that its coefficient is nonzero.  
We then define $\mathtt q_\ell :=\mathtt q_\ell (\w_2(0),\dots, \w_\ell(0);r(0),t_b)$ to be the value such that
\be\label{qn}
     \left(\frac{W(\z_\ell^1,\z_\ell)}{W(\z_\ell^1,\z_\ell^2)}(r(0))+\int_{r(0)}^{0} \frac{\z_\ell^1(r)\tilde {\mathcal F}_{z}^{\ell-1}(r)}{W(\z_\ell^1, \z_\ell^2)} \ dr \right)\mid_{\z_\ell(0)=\mathtt q_\ell} = 0.
\ee 
Therefore, if $\z_\ell(0)=\mathtt q_\ell$, then $\z_\ell(t)=O\big(\z_\ell^1(r(t))\big)=O\big((t_b-t)^{-\ell\al}\big)$.
Otherwise, $\z_\ell(t)=O\big(\z_\ell^2(r(t))\big)
    =O\big((t_b-t)^{-\ell-1}\big).$
In the latter case,  
the leading-order coefficient can be computed explicitly from the definitions of $\z_\ell^1$ and $\z_\ell^2$, the expression for $r(t)$ in \eqref{r(t)}, and the identity \eqref{eq r=r(z1)}. This yields
\beqa
    \mathcal K = \hat K 
    \frac{(\ell(1-\al-2\alpha \sigma r(0))+1)\sum_{i=0}^\infty f_i r(0)^i +(1-\al) r(0)(1+\sigma r(0))\sum_{i=0}^\infty i f_i r(0)^{i-1} }{(\ell+1-\ell\al)(1+\sigma r(0))^{2(\ell+1+\ell\al)/(1-\al)}} \label{mathcal K}
\eeqa where $\hat K =  (\frac{4}{(\ga+1)|\z_1(0)|})^{\ell+1} (1+\sigma r(0))^{2(\ell+1)/(\ga-1)}$. Notice that the numerator in \eqref{mathcal K} is $-\al r(0)^{\ell\al/(1-\al)}\w_\ell^1(r(0))$. By $f_0=1$, we have
$0<\z_\ell^1<-\w_\ell^1$ near $r=0$. This inequality persists up to $r=r(0)$: at $\z_\ell^1=0$, the homogeneous system gives
$\partial_r\z_\ell^1=-\al\w_\ell^1/((1-\al)r(1+\sigma r))>0$,
whereas at $\z_\ell^1=-\w_\ell^1$ it gives
$\partial_r(\z_\ell^1+\w_\ell^1)=-(\ell+1)\z_\ell^1/r<0$.
Simultaneous vanishing is excluded by uniqueness. Thus
$\w_\ell^1(r(0))<0$, and hence $\mathcal K>0$.
Combining the preceding decomposition with the Frobenius expansions and the asymptotics of $r(t)$ gives rise to the claimed leading term and remainder estimates.  
\end{proof}

\begin{remark}\label{Remark2.8} 
Lemma \ref{lemma: 1st n} shows that, before the first index $n$ for which $\z_n(0)\neq \mathtt q_n$,
the blowup rates of $\z_i(t)$ and $\w_i(t)$ are the same for all $i\in\{2,\dots,n-1\}$, namely
\[
\z_i,\w_i = O((t_b-t)^{-i\al}).
\]
If $n$ is the first index such that $\z_n(0)\neq \mathtt q_n$, then the blowup rates of $\z_n(t)$ and $\w_n(t)$ change to
\[
\z_n = O((t_b-t)^{-(n+1)})\ \text{ and }\ \w_n = O(\w_1(0)(t_b-t)^{-n-\al}) + O((t_b-t)^{-n\al}).
\]
It then suggests that the spatial regime in which the expansion \eqref{profile} remains valid shrinks as $t\to t_b$. These estimates motivate the spatial scale $x\sim(t_b-t)^{n/(n-1)}$ and the corresponding region
\be
\mathcal S = \{(t,x)|\ t\in[0,t_b),\ \frac{x}{(t_b-t)^{1+\frac{1}{n-1}}}\leq \delta_0\}, 
\ee
where $\delta_0>0$ is sufficiently small. The validity of the expansion in this region will be justified by the remainder
estimates below in the case of $\z_n(0)-\mathtt q_n>0$. This scale suggests that the solution converges to the self-similar form
\[
    \frac{\mu}{\theta} (t_b-t)^{-\frac{1}{n-1}} z(t, \theta (t_b-t)^{1/\mu} y ) \to  \bar z_\mu(y)  \text{ where }  y = \frac{x}{\theta(t_b-t)^{\frac1\mu}} \text{ and } \ n = \frac{1}{1-\mu}
\]
for $(t,x)$ near $(t_b,0)$. 
Indeed, the $y^n$ term in the expansion of $\bar z_\mu$ contributes a term proportional to $(t_b-t)^{-(n+1)}x^n$, consistent with the asymptotic behavior of $\z_n$. Thus, the first index $n$ for which
$\z_n(0)-\mathtt q_n>0$ determines the candidate self-similar exponent $\mu$.
\end{remark}

Our next goal is to rigorously justify the breakdown of the expansion \eqref{profile} in the coordinates $(t,x)$ and to study the transient behavior of solutions from being smooth to being H\"{o}lder continuous near the boundary. To this end, we will employ the Lagrangian approach via the method of characteristics and carry out a detailed analysis of two characteristics of the Euler system \eqref{EE z w} in the following sections.  


\section{Initial data preparation and characteristics} \label{section 3}
In this section, we establish the basic properties of the $1$- and $2$-characteristic flows under suitable assumptions on the initial data, from which the invertibility of the $2$-characteristic prior to the degeneration of the $1$-characteristics.

We first 
impose the following conditions on the initial data: 
    \begin{subequations}\label{inital data}
    \begin{align}
    z(0,x), w(0,x)\in &C^{n+1}([0,p_0]) \text{ satisfy } \eqref{profileID} \text{ and }\eqref{BC11}_{t=0},\label{initial assumption a}\\
            \z_1(0)<0, \ & \w_1(0)-\z_1(0)>0 \text{ for }x\in(0,p_0] \label{initial assumption d}\\
            \z_i(0)-\mathtt q_i = 0&,\quad\text{ for }i\in\{2,\dots,n-1\},\label{initial assumption e}\\
            \z_n(0)-\mathtt q_n\neq 0&,\label{initial assumption f}
    \end{align}
    \end{subequations}
    where $n\geq 2$ is an integer and $\mathtt q_i:=\mathtt q_i(\w_1(0),\dots,\w_i(0);r(0),t_b)$ is defined in Lemma \ref{lemma: 1st n}, see  \eqref{qn w1=0}, \eqref{qn}. We would like to remark here that  \eqref{initial assumption d} implies $\pa_x z(0,x)<0$ and $w(0,x)-z(0,x)>0$ for $x\in(0,p_0]$ for sufficiently small $p_0$.
    Subsequently, we will study the evolution in the characteristic domain 
\be\label{def domain}
\mathcal D^T := \{(t,x) |\ x\in[0,\eta(t,p_0)],\ t\in[0,T)\},
\ee
where $\eta$ denotes the $1$-characteristic defined in \eqref{def eta} and $T\in[0,t_b]$ is the maximal existence time. By the local well-posedness results of \cite{JM,LY}, we have $T>0$.
\begin{figure}[ht]
\centering
\begin{tikzpicture}[scale=0.8, >=stealth]

\draw[->, thick] (-3,0) -- (7,0) node[right] {$x$};
\draw[->, thick] (0,0) -- (0,5) node[above] {$t$};

\draw[thick]
    (0,4) .. controls (1.3,4.0) and (2.7,4.05) .. (3.7,4);
\node[below,scale=0.8] at (-1.5,2) {Vacuum region};
\draw[thick,red]
    (1.45,4)
    .. controls (1.65,3.2) and (2.35,1.15) ..
    (2.75,0);

\draw[thick,blue]
    (1.45,4)
    .. controls (1.95,3.15) and (2.85,1.05) ..
    (3.35,0);
\draw[thick,blue]
    (0.90,4)
    .. controls (1.35,3.10) and (2.20,1.00) ..
    (2.75,0);
\node[below,scale=0.8] at (2.75,0) {$q$};
\node[below,scale=0.8] at (3.35,0) {$p$};
\node[above,scale=0.8] at (0.7,4) {$\eta(T,q)$};
\node[above,scale=0.8] at (1.7,4) {$\phi(T,q)$};
\node[left,scale=0.8] at (0,4) {$T$};
\draw[thick,blue]
    (3.7,4)
    .. controls (4.15,3.45) and (5.10,1.15) ..
    (5.65,0);

\node[ draw, thick, inner sep=1pt,scale=0.8] (box) at (3.5,5)
    {$\phi(T,q)=\eta(T,p)$};

\draw[->, thick,dashed]
    (box.south west) -- (1.45,4);

\fill (3.7,4) circle (1.5pt);

\coordinate (P) at (5.05,1.25);
\fill (P) circle (1.5pt);

\fill (5.65,0) circle (1.5pt);
\node[right, above,scale=0.8] at (5.8,0) {$p_0$};

\draw[thick, red]
    (5.05,1.25)
    .. controls (5.12,0.85) and (5.20,0.40) ..
    (5.25,0);

\draw[dashed, thick]
    (0,1.25) -- (5.05,1.25);
\node[left] at (0,1.25)  {$s$};
\node[right,scale=0.8] at (5.05,1.25)  {$\eta(s,p_0)$};
\node[below,scale=0.8] at (5,0)  {$\phi_s^{-1}(\eta(s,p_0))$};
\end{tikzpicture}
\caption{The blue curves represent the 1-characteristics, while the red curves represent the 2-characteristics.}
\label{fig:characteristics}
\end{figure}
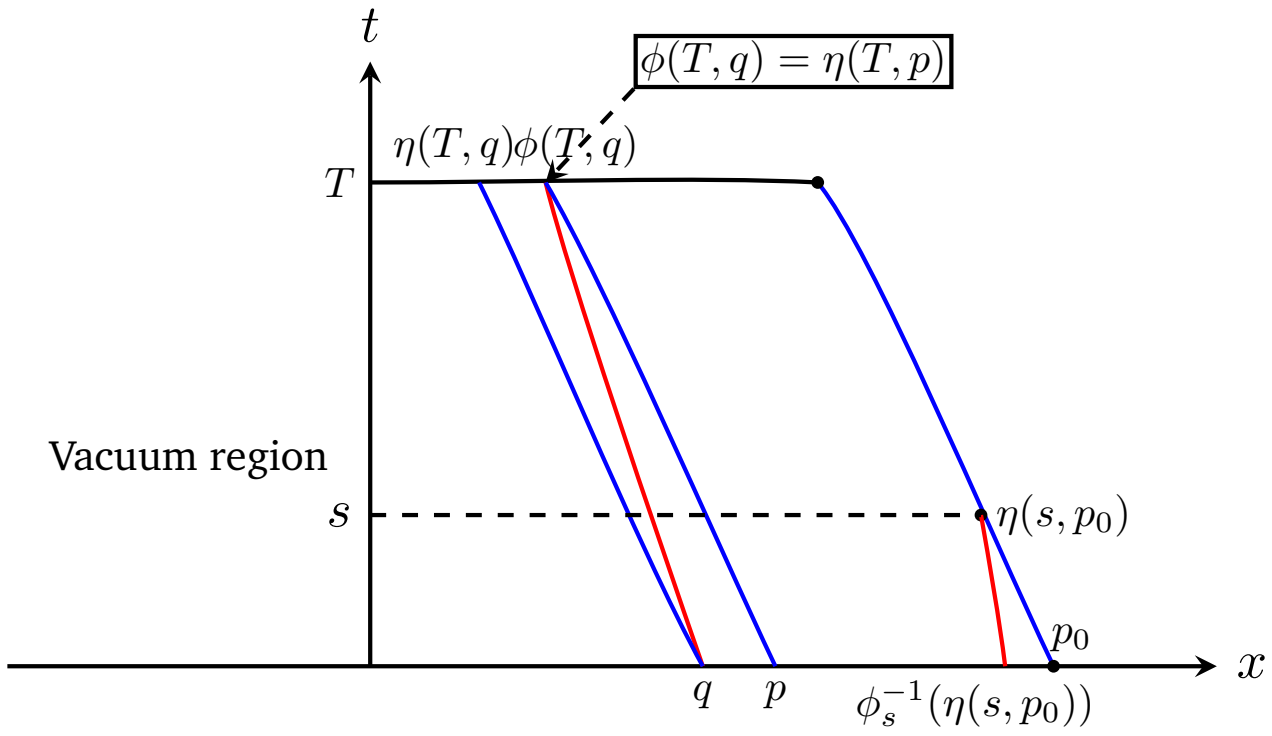

We now introduce the 1-characteristic $\eta$ which satisfies 
\beqa\label{def eta}
    \begin{cases}
        \frac{d\eta(t,p)}{dt} = \la_1(t,\eta(t,p))=\frac{\ga+1}{4}z(t,\eta)+\frac{3-\ga}{4}w(t,\eta),\\
        \eta(0,p) = p,
    \end{cases} t\geq 0,\ p\in[0,p_0].
\eeqa
The corresponding domain is given by 
\be\label{DpT}
    \mathcal D_p^T = \{(t,p)|t\in [0,T), p\in[0,p_0]\}.
\ee
The 2-characteristic $\phi$:
\beqa\label{def phi}
    \begin{cases}
        \frac{d\phi(t,q)}{dt} = \la_2(t,\phi(t,q))=\frac{\ga+1}{4}w(t,\phi)+\frac{3-\ga}{4}z(t,\phi),\\
        \phi(0,q) = q,
    \end{cases} t\geq 0,\ q\in[0,p_0].
\eeqa
The corresponding domain is given by 
\be\label{DTq}
    \mathcal D_q^T = \{(t,q)| t\in[0,\min\{T,\tau(q)\}),\ q\in[0,p_0]\}.
\ee
where $\tau(q)$ is defined to be the first positive time such that $\phi(\tau(q),q) = \eta(\tau(q),p_0)$.
We can then solve the system \eqref{EE z w}
\be\label{eq: zeta=z0}
    z(t,\eta(t,p)) = z(0,p)\qquad\text{and}\qquad w(t,\phi(t,q)) = w(0,q).
\ee
Differentiating the identity for $z$ in \eqref{eq: zeta=z0} with respect to $p$, we obtain
\[
  \pa_p \eta(t,p) \pa_x z(t,\eta(t,p)) = \partial_p z(0,p) 
  \neq 0 \Rightarrow |\pa_x z(t,\eta(t,p))| = \infty \text{ iff } \pa_p \eta(t,p)=0.
\]
Thus, gradient blowup is characterized by the degeneration of the $1$-characteristic map. An analogous characterization holds for $w$ along the $2$-characteristics whenever $\pa_q w(0,q)\neq 0$.

Since $z$ and $w$ are transported along different characteristic families, we introduce the map $Q(t,p)$ defined implicitly by
\be\label{def Q(t,p)}
    \eta(t,p)=\phi(t,Q(t,p)) .
\ee
This map relates the labels of the two characteristics passing through the same spacetime point and will be detailedly studied in Section \ref{sec5}. We first establish several properties of the characteristic maps at the vacuum boundary.
\begin{lemma}\label{boundary}
Let $\ga\in(1,3)$ and $(z(0,x),w(0,x))$ satisfy  the initial conditions \eqref{inital data}. Assume that smooth solution exists in $t\in[0,T)$ with $T\in(0,t_b]$ where $t_b=:t_b(\z_1(0),\w_1(0))$ is defined in \eqref{tb}. For $t\in[0,T)$, $z(t,0) = w(t,0) = 0$ and $\eta(t,0)=\phi(t,0)=0$. In particular, the boundary remains fixed at $x=0$ throughout the interval $[0,T)$.
\end{lemma}
\begin{proof}
Let $x=b(t)$ denote the vacuum boundary satisfying $b'(t)= u(t,b(t))$ and $b(0)=0$. Let $Z(t)= z(t,b(t))$ and $W(t)= w(t,b(t))$. From \eqref{EE z w} and \eqref{characteristic speeds}, we obtain the ODE system for $(Z,W)$: 
\[
    \frac{d}{dt}
    \begin{pmatrix}
        Z\\
        W
    \end{pmatrix}
    =
  \frac{\gamma-1}{4}
    \begin{pmatrix}
        - z_x(t,b(t)) &  z_x(t,b(t))\\
        w_x(t,b(t)) & - w_x(t,b(t))
    \end{pmatrix}
    \begin{pmatrix}
        Z\\
        W
    \end{pmatrix}.
\]
Since $z_x(t,b(t))$ and $w_x(t,b(t))$ are continuous on $[0,T]$ and $Z(0)=z(0,0)=W(0)=w(0,0)=0$, 
uniqueness for linear ODE systems yields $Z(t)=W(t)=0$, for $t\in[0,T)$. 
Therefore, $b'(t)= u (t,b(t))= \frac{Z(t)+ W(t)}{2} =0$, resulting in $b(t)=0$. Hence, 
\[
    z(t,0)=w(t,0)=0, \ t\in[0,T).
\]
It is a routine matter to check that the constant curve $x=0$ solves both characteristic ODEs issuing from the origin. Since $z(t,x)$ and $w(t,x)$ are Lipschitz continuous at $x=0$, by uniqueness of the characteristic ODEs, $\eta(t,0)=\phi(t,0)=0$ for $t\in[0,T)$. 
\end{proof}
 We next establish the interior properties needed to show that the first loss of regularity occurs at the boundary.
\begin{lemma}\label{sign properties}
Let $\gamma\in(1,3)$, and suppose that the initial data $(z(0,x),w(0,x))$ satisfy \eqref{inital data}. Assume that a smooth solution exists on $[0,T)$ for some $T\in(0,t_b]$. Let $p_0>0$ be sufficiently small. Then, for every $t\in(0,T)$ and every $x,p,q\in(0,p_0]$ for which the corresponding quantities are defined, the following properties hold: 
\begin{enumerate}
    \item[(1)] $\partial_p\eta(t,p)>0$, $\partial_q\phi(t,q)>0$; 
    \item[(2)] $ \la_1(t,x)< \la_2(t,x) $. Therefore, $0<Q(t,p)\leq p$.
\end{enumerate}
\end{lemma}
\begin{proof}
    For (1), the positivity of $\partial_p\eta(t,p)$ and $\partial_q\phi(t,q)$ follows from the smoothness of the solution. 
    We now establish (2). Since
    \begin{align*}
        \frac{d}{dt} \left( w(t,\eta(t,p)) - \z(t,\eta(t,p)) \right) = -\frac{\ga-1}{2}\pa_x  w(t,\eta(t,p)) \left( w(t,\eta(t,p)) - z(t,\eta(t,p)) \right).
    \end{align*}
    The positivity of $w-z$ preserves. Then,
    \[
    \la_1(t,x) - \la_2(t,x) = \frac{\ga-1}{2}(z(t,x)-w(t,x))<0.
    \]
    Immediately, we obtain that $\eta(t,q)<\phi(t,q)$ which implies $0<Q(t,p)\leq p$.  
\end{proof}

We now state the main theorem of this paper, whose proof will be developed in the subsequent sections.
\begin{theorem}\label{main thm}
Let $\gamma\in(1,3)$ and $n\ge2$ be the first index such that $\z_n(0)-\mathtt q_n\neq 0$. Set $\mu=\frac{n-1}{n}$. Suppose that the initial data $(z(0,x),w(0,x))$ satisfy \eqref{inital data} with $p_0$ to be sufficiently small . 
Depending on the sign of $\z_n(0)-\mathtt q_n$,
the corresponding solution to \eqref{EE z w} exhibits the following properties:

\vspace{0.1cm}
\noindent\textbf{Case I: When $\z_n(0)-\mathtt q_n<0$},  
the first gradient blowup in the local characteristic domain \eqref{DpT} happens at $\big(T,\eta(T,p_0)\big)$ with $T<t_b$. 
More precisely,  
\be\label{eta <0}
    \lim_{t\to T^-}\pa_p\eta(t,p_0)=0, \ \ \pa_p\eta(t,p)>0 \text{ for } (t,p)\in \mathcal D^{T}_p \cup \{(T,p)| 0\leq p< p_0\}.
\ee
Moreover,
\be\label{phi <0}
\pa_q \phi(t,q)>0 \text{ for } (t,q) \in \overline{\mathcal D^T_{q}}
\ee
where $D^T_q$ is defined in \eqref{DTq}. 

\vspace{0.1cm}
\noindent\textbf{Case II: When $\z_n(0)-\mathtt q_n>0$,} the followings hold: 
\vspace{-0.2cm}
\begin{enumerate}
\item{\textbf{First gradient blow-up}:} there exists a finite time $t_b>0$, defined in \eqref{tb}, such that the solution remains regular for $0\le t<t_b$, and its first gradient blow-up occurs at $(t,x)=(t_b,0)$. In particular,
for $t\in[0,t_b)$, we have
\beqa\label{revised expansion of eta}
\eta(t,p)&=\sum_{i=1}^{n-1} \eta_i(t)p^i+(\z_n(0)-q_n) {\mathrm{K}}p^n+O(\w_1(0)(t_b-t)^{1-\al}p^n,\eta_1(t)p^n,p^{n+\mathtt b})
\eeqa
with $\mathtt b = \min\{1,(n-1)(1-\al)\}$, $\eta_1(t) = O(t_b-t)$ and $\eta_i(t) = \eta_1(t)\big(\frac{\z_i(0)}{\z_1(0)}+O((t_b-t)^{2(1-\al)})\big)$ for $i\in\{2,\dots,n-1\}$. Here ${\mathrm K} =\mathcal K (\frac{\ga+1}{4})^{n+1}(-\z_1(0))^{n}$ where $\mathcal K$ is defined in Lemma \ref{lemma: 1st n}. 
\item{\textbf{Asymptotic behavior of the $1$-characteristic $\eta$ and $z(t,x)$}:} at $t=t_b$, the $1$-characteristic flow satisfies
\be\label{eta(tb)}
    \eta(t_b,p)=(\z_n(0)-q_n)\mathrm Kp^n + O(p^{n+\mathtt b}).
\ee
And for any fixed $y>0$, 
\be
   \lim_{t \to t_b^- } \frac{\mu}{\theta} (t_b-t)^{-\frac{1}{n-1}} z(t, \theta (t_b-t)^{1/\mu} y ) = \bar z_\mu(y)
\ee
where $\bar z_\mu$ is the self-similar solution constructed in \cite{JLN2025} (cf. \eqref{E:BurgersSS}), and $\theta$ is defined in Theorem \ref{Thm behavior of z}.

\item{\textbf{Asymptotic behavior of the $2$-characteristic $\phi$ and $w(t,x)$}:} at $t=t_b$, the $2$-characteristic flow satisfies
 \be\label{phi asy}
        \phi(t_b,q) = M q^{\frac{1}{1-\al \mu}} + o(q^{\frac{1}{1-\al \mu}} )
    \ee
    where $M>0$ is a positive constant. Consequently,
    \be\label{w asy}
        w(t_b,x) = \w_1(0) M^{-(1-\al \mu)} x^{1-\al \mu} + o(x^{1-\al\mu}).
    \ee
\end{enumerate}
\end{theorem}

\begin{proof}
Case I follows from Proposition \ref{Prop: T<tb}. For assertion (1) of Case II, Proposition \ref{blowup point} shows that the first gradient blowup occurs at $(t,x) = (t_b,0)$. Combining Proposition \ref{prop: expansion eta} with Lemma \ref{lemma remainder} yields the expansion \eqref{revised expansion of eta}. For assertion (2), evaluating \eqref{revised expansion of eta} at $t=t_b$ gives \eqref{eta(tb)}, and Theorem \ref{Thm behavior of z} establishes the convergence of
$z(t,x)$. Finally, assertion (3) follows from Theorem \ref{thm w}.
\end{proof}

\section{Analysis of 1-characteristic $\eta$} \label{sec 4}
In this section, 
we determine the first $n$ Taylor coefficients of the
$1$-characteristic flow $\eta(t,p)$ at the vacuum boundary $p=0$.
We write
\beqa\label{expansion of eta}
\eta(t,p)&=\eta_1(t)p+\cdots+\eta_n(t)p^n+R(t,p),\text{ for }p\in[0,p_0].
\eeqa
Since $\eta(0,p) = p$ from \eqref{def eta}, we have
\be\label{initial data coefficients}
    \eta_1(0) =1\text{ and }\eta_i(0) =0\text{ for }i\geq 2.
\ee
Moreover, as long as the solution is smooth, the above expansion should be valid in an interval $[0,p_0]$. 
We first show the explicit expression of $\eta_1(t)$.
\begin{lemma}\label{lemma eta1}
   Let $\gamma\in(1,3)$ and $(z(0,x),w(0,x))$ satisfy \eqref{inital data}. 
  Assume further that the corresponding classical solution to \eqref{EE z w} exists on $[0,T)$ for some $T\in(0,t_b]$, and that the expansion \eqref{expansion of eta} of $\eta$ holds on this interval. Then, 
    \be\label{eta_1}
     \eta_1(t) = \frac{\z_1(0)}{\z_1(t)}.
    \ee
\end{lemma}
\begin{proof}
    By applying  $\pa_p$ to \eqref{def eta} and evaluating at $p=0$, we then obtain
\begin{align*}
    \frac{d\eta_1(t)}{dt} = A_1(t)\eta_1(t),\qquad \eta_1(0)=1.
\end{align*}
Therefore,
\[
    \eta_1(t) = e^{\int_0^t A_1(s) \ ds} = e^{\int_0^t -\frac{1}{\z_1(s)}\frac{d\z_1(s)}{ds}\ ds} = \frac{\z_1(0)}{\z_1(t)}.
\]
where we have used \eqref{ode of z1w1} in the second equality. 
\end{proof}

For $i\geq 2$, the expression becomes more involved. We first derive an alternative form of the ODE satisfied by $\frac{\eta_i(t)}{\eta_1(t)}$, using the representation \eqref{eta_1}.
\begin{lemma}\label{le etai} 
      Let $\gamma\in(1,3)$ and $(z(0,x),w(0,x))$ satisfy \eqref{inital data}. 
  Assume further that the corresponding classical solution to \eqref{EE z w} exists on $[0,T)$ for some $T\in(0,t_b]$, and that the expansion \eqref{expansion of eta} of $\eta$ holds on this interval. Then, 
    \beqa\label{ode eta_i}
       \frac{d}{dt}(\frac{\eta_i(t)}{\eta_1(t)}) &= -\z_1^{i-1}(0)\frac{d}{dt}\Bigg(\frac{\z_i(t)}{\z_1^i(t)})  + \sum_{\ell=2}^{i-1}\frac{\z_\ell(t)}{\z_1^\ell(t)} \sum_{\substack{j_1+\cdots+j_\ell=i\\j_1,\dots,j_\ell\geq 1}}\frac{\eta_{j_1}(t)}{\z_1^{j_1-1}(0)\eta_1(t)}\cdots\frac{\eta_{j_\ell}(t)}{\z_1^{j_\ell-1}(0)\eta_1(t)} \Bigg).
    \eeqa
\end{lemma}
\begin{proof} 
   By applying  $\pa_p^i$ to \eqref{def eta} and evaluating at $p=0$, we obtain
\begin{align*}
     \frac{d\eta_i(t)}{dt} =
    A_1(t)\eta_i(t) + \sum_{\ell=2}^i  
   A_\ell(t) \sum_{\substack{j_1+\cdots+j_\ell=i\\j_1,\dots,j_\ell\geq 1}}\eta_{j_1}(t)\cdots\eta_{j_\ell}(t),\quad \text{ for } i\geq 2.
\end{align*}
Now, our goal is to rewrite the ODE for $\eta_i$ for $i\geq 2$ into the form \eqref{ode eta_i}. We first notice that
\beqa
    \frac{d}{dt}(\frac{\eta_i(t)}{\eta_1(t)}) &= \frac{1}{\eta_1(t)}\sum_{\ell=2}^i 
A_\ell(t)\sum_{\substack{j_1+\cdots+j_\ell=i\\j_1,\dots,j_\ell\geq 1}}\eta_{j_1}(t)\cdots\eta_{j_\ell}(t) \\
    &= A_i(t)\eta_1^{i-1}(t) + \sum_{\ell=2}^{i-1} \z_1^{i-1}(0)\frac{A_\ell(t)}{\z_1^{\ell-1}(t)}\sum_{\substack{j_1+\cdots+j_\ell=i\\j_1,\dots,j_\ell\geq 1}}\frac{\eta_{j_1}(t)}{\z_1^{j_1-1}(0)\eta_1(t)}\cdots\frac{\eta_{j_\ell}(t)}{\z_1^{j_\ell-1}(0)\eta_1(t)}.
\eeqa
where we have used the identity \eqref{eta_1} in the second equality and when $i=2$, the second term is absent. 
By using the ODE equation for $\z_i(t)$ in \eqref{eq znwn} and the identity \eqref{eta_1}, we have
\be\label{eq A_i/z_1^i-1}
     A_i(t)\eta_1^{i-1}(t)=z_1^{i-1}(0)\frac{A_i(t)}{\z_1^{i-1}(t)} = -\z_1^{i-1}(0)\frac{d}{dt}(\frac{\z_i(t)}{\z_1^i(t)}) -\z_1^{i-1}(0) \sum_{\ell=2}^{i-1} (i+1-\ell)\frac{A_\ell(t)}{\z_1^{\ell-1}(t)}\frac{\z_{i+1-\ell}(t)}{\z_1^{i+1-\ell}(t)}.
\ee
We then have
\[
    \frac{1}{\z_1^{i-1}(0)}\frac{d}{dt}(\frac{\eta_i(t)}{\eta_1(t)}) = -\frac{d}{dt}(\frac{\z_i(t)}{\z_1^i(t)}) +\sum_{\ell=2}^{i-1}\frac{A_\ell(t)}{\z_1^{\ell-1}(t)}\Bigg( \sum_{\substack{j_1+\cdots+j_\ell=i\\j_1,\dots,j_\ell\geq 1}}\frac{\eta_{j_1}(t)}{\z_1^{j_1-1}(0)\eta_1(t)}\cdots\frac{\eta_{j_\ell}(t)}{\z_1^{j_\ell-1}(0)\eta_1(t)} - \sum_{\ell=2}^{i-1} (i+1-\ell)\frac{\z_{i+1-\ell}(t)}{\z_1^{i+1-\ell}(t)}\Bigg) 
\]
We notice that 
\begin{align*}
    &\frac{d}{dt} \Big(\sum_{\ell=2}^{i-1}\frac{\z_\ell(t)}{\z_1^\ell(t)} \sum_{\substack{j_1+\cdots+j_\ell=i\\j_1,\dots,j_\ell\geq 1}}\frac{\eta_{j_1}(t)}{\z_1^{j_1-1}(0)\eta_1(t)}\cdots\frac{\eta_{j_\ell}(t)}{\z_1^{j_\ell-1}(0)\eta_1(t)} \Big)\\
    =&\sum_{\ell=2}^{i-1}\frac{d}{dt}(\frac{\z_\ell(t)}{\z_1^\ell(t)} )\sum_{\substack{j_1+\cdots+j_\ell=i\\j_1,\dots,j_\ell\geq 1}}\frac{\eta_{j_1}(t)}{\z_1^{j_1-1}(0)\eta_1(t)}\cdots\frac{\eta_{j_\ell}(t)}{\z_1^{j_\ell-1}(0)\eta_1(t)} \\
    &+\sum_{\ell=2}^{i-1}\frac{\z_\ell(t)}{\z_1^\ell(t)} \sum_{\substack{j_1+\cdots+j_\ell=i\\j_1,\dots,j_\ell\geq 1}}\frac{d}{dt}(\frac{\eta_{j_1}(t)}{\z_1^{j_1-1}(0)\eta_1(t)})\cdots\frac{\eta_{j_\ell}(t)}{\z_1^{j_\ell-1}(0)\eta_1(t)}+\cdots+\frac{\eta_{j_1}(t)}{\z_1^{j_1-1}(0)\eta_1(t)}\cdots\frac{d}{dt}(\frac{\eta_{j_\ell}(t)}{\z_1^{j_\ell-1}(0)\eta_1(t)}) \\
    =&\sum_{\ell=2}^{i-1}\Big(-\frac{A_\ell(t)}{\z_1^{\ell-1}(t)}-\sum_{k=2}^{\ell-1} (\ell+1-k)\frac{A_k(t)}{\z_1^{k-1}(t)}\frac{\z_{\ell+1-k}(t)}{\z_1^{\ell+1-k}(t)}\Big)\sum_{\substack{j_1+\cdots+j_\ell=i\\j_1,\dots,j_\ell\geq 1}}\frac{\eta_{j_1}(t)}{\z_1^{j_1-1}(0)\eta_1(t)}\cdots\frac{\eta_{j_\ell}(t)}{\z_1^{j_\ell-1}(0)\eta_1(t)} \\
    &+\underbrace{\sum_{\ell=2}^{i-1}\ell \frac{\z_\ell(t)}{\z_1^\ell(t)} \sum_{k=2}^{i-\ell+1} \frac{A_k(t)}{\z_1^{k-1}(t)}\sum_{\substack{r_1+\cdots+r_{k+\ell-1}=i\\r_1,\dots,r_{k+\ell-1}\ge 1}}\frac{\eta_{r_1}(t)}{\z_1^{r_1-1}(0)\eta_1(t)}\cdots\frac{\eta_{r_{k+\ell-1}}(t)}{\z_1^{r_{k+\ell-1}-1}(0)\eta_1(t)} }_{=:I}
\end{align*}
where we replace the derivative in the first summation by \eqref{eq A_i/z_1^i-1} and derivative in the second summation by using the identity
\begin{align*}
   &\sum_{\ell=2}^{i-1}\frac{\z_\ell(t)}{\z_1^\ell(t)} \sum_{\substack{j_1+\cdots+j_\ell=i\\j_1,\dots,j_\ell\geq 1}}\frac{d}{dt}(\frac{\eta_{j_1}(t)}{\z_1^{j_1-1}(0)\eta_1(t)})\cdots\frac{\eta_{j_\ell}(t)}{\z_1^{j_\ell-1}(0)\eta_1(t)}+\cdots+\frac{\eta_{j_1}(t)}{\z_1^{j_1-1}(0)\eta_1(t)}\cdots\frac{d}{dt}(\frac{\eta_{j_\ell}(t)}{\z_1^{j_\ell-1}(0)\eta_1(t)}) \\
   =&  \ell \sum_{\substack{j_1+\cdots+j_\ell=i\\j_1,\dots,j_\ell\geq 1}} \sum_{k=2}^{j_1} \frac{A_k(t)}{\z_1^{k-1}(t)}\sum_{\substack{r_1+\cdots+r_k=j_1\\r_1,\dots,r_k\ge 1}}\frac{\eta_{r_1}(t)}{\z_1^{r_1-1}(0)\eta_1(t)}\cdots\frac{\eta_{r_\ell}(t)}{\z_1^{r_k-1}(0)\eta_1(t)} \frac{\eta_{j_2}(t)}{\z_1^{j_1-1}(0)\eta_1(t)}\cdots\frac{\eta_{j_\ell}(t)}{\z_1^{j_\ell-1}(0)\eta_1(t)} \\
   =& \ell \sum_{k=2}^{i-\ell+1} \frac{A_k(t)}{\z_1^{k-1}(t)}\sum_{\substack{r_1+\cdots+r_{k+\ell-1}=i\\r_1,\dots,r_{k+\ell-1}\ge 1}}\frac{\eta_{r_1}(t)}{\z_1^{r_1-1}(0)\eta_1(t)}\cdots\frac{\eta_{r_{k+\ell-1}}(t)}{\z_1^{r_{k+\ell-1}-1}(0)\eta_1(t)}
\end{align*}
where we have relabel the indices in the last step. By replacing $k+\ell-1 =m$, we have
\[
    I = \sum_{m=3}^{i} (m+1-k)\sum_{k=2}^{m-1} \frac{A_k(t)}{\z_1^{k-1}(t)}\sum_{\substack{r_1+\cdots+r_{m}=i\\r_1,\dots,r_{m}\ge 1}}\frac{\eta_{r_1}(t)}{\z_1^{r_1-1}(0)\eta_1(t)}\cdots\frac{\eta_{r_{m}}(t)}{\z_1^{r_{m}-1}(0)\eta_1(t)}.
\]
Hence, we obtain
\begin{align*}
     &\frac{d}{dt} \Big(\sum_{\ell=2}^{i-1}\frac{\z_\ell(t)}{\z_1^\ell(t)} \sum_{\substack{j_1+\cdots+j_\ell=i\\j_1,\dots,j_\ell\geq 1}}\frac{\eta_{j_1}(t)}{\z_1^{j_1-1}(0)\eta_1(t)}\cdots\frac{\eta_{j_\ell}(t)}{\z_1^{j_\ell-1}(0)\eta_1(t)} \Big)\\
     =& -\sum_{\ell=2}^{i-1}\frac{A_\ell(t)}{\z_1^{\ell-1}(t)}\Bigg( \sum_{\substack{j_1+\cdots+j_\ell=i\\j_1,\dots,j_\ell\geq 1}}\frac{\eta_{j_1}(t)}{\z_1^{j_1-1}(0)\eta_1(t)}\cdots\frac{\eta_{j_\ell}(t)}{\z_1^{j_\ell-1}(0)\eta_1(t)} - \sum_{\ell=2}^{i-1} (i+1-\ell)\frac{\z_{i+1-\ell}(t)}{\z_1^{i+1-\ell}(t)}\Bigg) 
\end{align*}
This completes the proof.
\end{proof}

With the above identity, the expression is now clear.
\begin{proposition}\label{prop: expansion eta}
  Let $\gamma\in(1,3)$ and $(z(0,x),w(0,x))$ satisfy \eqref{inital data}. 
  Assume further that the corresponding classical solution to \eqref{EE z w} exists on $[0,T)$ for some $T\in(0,t_b]$, and that the expansion \eqref{expansion of eta} of $\eta$ holds on this interval. Recall that $n$ denotes the first index such that $\z_n(0)-\mathtt q_n\neq0$, as specified in \eqref{inital data}. 
Then,
\beqa\label{eq etai}
    \eta_i(t) &= \eta_1(t)\Bigg(\z_1^{i-1}(0) \Big( \frac{\z_i(0)}{\z_1^i(0)}-\frac{\z_i(t)}{\z_1^i(t)}\Big)+P_i(t) \Bigg)
\eeqa
where $P_i(t) := P_i (\frac{\z_2(t)}{\z_1^2(t)},\dots,\frac{\z_{i-1}(t)}{\z_1^{i-1}(t)})$ is a polynomial. 
Moreover,  
when $t_b-t$ is sufficiently small, we have
\begin{align}
 \eta_1(t) &= \frac{-(\ga+1)\z_1(0)}{4} (t_b-t) +  O\left (\w_1(0) (t_b-t)^{2-\al}\right )\label{asy eta1},\\
    \eta_i(t) &=\eta_1(t)\Big(\frac{\z_i(0)}{\z_1(0)}  + O(p_i(0)(t_b-t)^{2(1-\al)})\Big),\text{ for }i\in\{2,\dots,n-1\}\label{asy eta_i},\\
    \eta_n(t) &=(\frac{\ga+1}{4})^{n+1} (\z_n(0)-\mathtt q_n)\mathcal K (-\z_1(0))^{n}+ O(\w_1(0)(t_b-t)^{1-\al})+ O((t_b-t)) 
    \label{asy eta_n}
\end{align}
where $p_i(0)$ is a polynomial of $\w_2(0),\dots,\w_{i-1}(0)$ and $\mathcal K$ is defined in Lemma \ref{lemma: 1st n}. 
\end{proposition}

\begin{proof}
\eqref{eq etai} is a direct consequence of Lemma \ref{le etai}.  
\eqref{asy eta1} follows from \eqref{asy z1} and Remark \ref{asy 3.15}. And, \eqref{asy eta_i} 
follows from Lemma \ref{lemma asy z1w1} and Lemma \ref{lemma: 1st n}. For \eqref{asy eta_n},  \eqref{eq etai} tells 
\[
    \eta_n(t) = \eta_1(t)\Bigg(\z_1^{n-1}(0) \Big( \frac{\z_n(0)}{\z_1^n(0)}-\frac{\z_n(t)}{\z_1^n(t)}\Big) \Bigg) + l.o.t
\]
where $l.o.t$ are lower order terms with respect to $t_b-t$. Then, by using Lemma \ref{lemma asy z1w1}, Lemma \ref{lemma: 1st n} and \eqref{asy eta1}, we expand
\begin{align*}
    \eta_n(t) &= -\eta_1(t)\z_1^{n-1}(0)\frac{\z_n(t)}{\z_1^n(t)} +\eta_1(t) O(1)+ l.o.t \\
    &=  (\frac{\ga+1}{4})^{n+1}(-\z_1(0))^{n}(t_b-t) \frac{(\z_n(0)-\mathtt q_n)\mathcal K}{(t_b-t)^{n+1}} (t_b-t)^{n} + O(\w_1(0)(t_b-t)^{1-\al})+\eta_1(t) O(1)+ l.o.t.
\end{align*}
This completes the proof. 
\end{proof}
\section{Characteristic Estimates and the First Gradient Singularity}\label{sec5}

In this section, we study the two characteristic Jacobians $\pa_p\eta(t,p)$ and $\pa_q \phi(t,q)$. We first recall from \eqref{def Q(t,p)} that $Q(t,p)$ is the initial label  of the 2-characteristic passing through $(t,\eta(t,p))$ so that $\eta(t,p) = \phi (t,Q(t,p) )$.  
In particular, $z(t,\eta(t,p))= z(0,p)$ and $w(t, \eta(t,p)) = w(0, Q(t,p))$. It is easy to derive $\pa_t Q$ as 
\be\label{patQ}
    \pa_t Q(t,p) = -\frac{\ga-1}{2} \frac{w(0,Q(t,p))-z(0,p)}{\pa_q \phi(t,Q(t,p))}, 
\ee
while $\pa_p Q(t,p) = \pa_p \eta(t, p )/ \pa_q \phi (t, Q(t,p))$. 
From \eqref{profileID},  
\beqa \label{g(q,p)}
    w(0,Q(t,p))-z(0,p)  \geq \begin{cases}
        & - \z_1(0) p + O(p^2) \text{ when } \w_1(0)\geq 0,\\
        &(\w_1(0) - \z_1(0)) p + O(p^2)\text{ when } \w_1(0)< 0,
    \end{cases}
\eeqa
where we have used Lemma \ref{sign properties} for the second case. For both cases, we have $w(0,Q(t,p))-z(0,p) >0$ for $p\in(0,p_0]$ for sufficiently small $p_0$. Since $\pa_q\phi>0$, \eqref{patQ} gives $\pa_t Q<0$. Hence for each $p>0$, we may use $\varrho= Q(t,p)$ in place of $t$ and 
the coordinate transformation
\[
 (t,p) \to (\varrho, p)\qquad \text{ where }\varrho = Q(t,p)
\]
is invertible for $t\in[0,T)$ and $p\in(0,p_0)$. In these coordinates the physical time $t=t(\rho, p)$   satisfies  
\begin{equation}\label{CoVt}
\pa_\rho t = - \frac{2}{\gamma-1} \frac{\pa_q \phi(t,\rho)}{ w(0,\rho) - z(0,p) }, \quad \pa_p t = \frac{2}{\gamma-1} \frac{\pa_p \eta(t,p)}{ w(0,\rho) - z(0,p) }, 
\end{equation}
and $t=0$ corresponds to the diagonal  $\rho = p$. 

To simplify the equations for the characteristic Jacobians in these coordinates, we introduce the weighted characteristic Jacobians   
\be\label{AB}
         A(\varrho,p) = \left(\frac{g(\varrho,p)}{p}\right)^{\kappa}\pa_p\eta(t,p)\ \text{ and }\ B(\varrho,p) = \left(\frac{g(\varrho,p)}{p}\right)^\kappa\pa_q\phi(t,\varrho)
\ee
where 
\be\label{def g}
     g(\varrho,p) = w(0,\varrho) -z(0,p) \text{ and }\kappa =\frac{\al}{1-\al}.
\ee
Here the derivatives of $\eta$ and $\phi$ are taken in their original characteristic coordinates before composition with the coordinate transformation. With this choice of weight,  
$A$ and $B$ satisfy the following coupled linear system: 
\beqa\label{ode varrho}
    \pa_\varrho   A(\varrho,p)&=- \frac{1}{1-\al}\frac{\pa_p z(0,p)}{g(\varrho,p)}  B(\varrho,p) \quad \text{ and }\quad
\pa_p   B(\varrho,p)= \frac{1}{1-\al}\frac{\pa_\varrho w(0,\varrho)}{g(\varrho,p)} A(\varrho,p) - \frac{\kappa}{p} B(\varrho,p),
\eeqa
with the  
data at $\varrho=p$
\[
     A(p,p) =  B(p,p) = \left(\frac{g(p,p)}{p}\right)^\kappa.
\]
By Lemma \ref{sign properties}, $0<Q(t,p)\leq p$ for $(t,p)\in\mathcal D^T_p$ and $p>0$. Since $0<\varrho \le p $, the range of $\varrho$ shrinks to $0$ as $p\to 0$. 
To study the limiting behavior near the vacuum boundary, we  introduce the normalized variable $\xi = \frac{\varrho}{p}$ so that  $0<\xi \le 1$, and define  
\be\label{mathcal ABG}
     \mathcal A(\xi,p) = A(\xi p,p),\ \mathcal B(\xi ,p) = B(\xi p ,p), \text{ and }\mathcal G(\xi,p) = g(\xi p ,p).
\ee
We extend the domain to 
\[
    (\xi, p) \in \{\xi\in(0,1],\ p\in[0,p_0] \}.
\]
Then the system \eqref{ode varrho} becomes
\beqa\label{ode xi}
    \pa_\xi  \mathcal A(\xi,p)&=- \frac{1}{1-\al}\frac{p\pa_p z(0,p)}{\mathcal G(\xi ,p)} \mathcal B(\xi,p),\\
p\pa_p  \mathcal B(\xi,p)-\xi\pa_\xi  \mathcal B(\xi,p)+\kappa \mathcal B(\xi,p)&= \frac{1}{1-\al}\frac{p\pa_\varrho w(0,\xi p)}{\mathcal G(\xi ,p)}\mathcal A(\xi,p),
\eeqa
with the data
\be\label{mathcal AB id}
    \mathcal A(1,p) = \mathcal B(1,p) = \left(\frac{\mathcal G(1,p)}{p}\right)^\kappa.
\ee

We first aim to show the following lemma:
\begin{lemma}\label{lemma uniform bounds}
Let $\ga\in(1,3)$, and $(z(0,x),w(0,x))$ satisfy \eqref{inital data}. Then, there exists $p_0$ to be sufficiently small such that the system \eqref{ode xi}, with the prescribed data \eqref{mathcal AB id} at $\xi=1$, admits a unique solution $(\mathcal A, \mathcal B)$ on $(0,1]\times [0,p_0]$. For every $0\leq i\leq n$, the derivatives $(\pa_p^i \mathcal A, \pa_p^i \mathcal B)$ extend continuously to 
\[
    (\xi,p)\in [0,1] \times [0,p_0],
\]
and satisfies
\be\label{uniform bound}
    \sup_{0\leq \xi\leq 1, 0\leq p \leq p_0}\Big(|\pa_p^i \mathcal A(\xi,p)| +  |\pa_p^i \mathcal B(\xi,p)| \Big)\leq M_0, 
\ee
where $M_0$ depends only  on the data \eqref{inital data} and $\gamma$. Moreover, whenever the physical change of variables $\xi=\frac{Q(t,p)}{p}$ is well-defined, this solution agrees with the transformed quantities obtained from the classical solution.
\end{lemma}
\begin{proof} We will first derive the integral forms formally satisfied by $\mathcal A$ and $\mathcal B$. 
By using the Duhamel formula, the solution of \eqref{ode xi} with the data \eqref{mathcal AB id} is given by
\beqa\label{mathcal A}
    \mathcal A(\xi,p) &= \left(\frac{\mathcal G(1,p)}{p}\right)^\kappa + \frac{1}{1-\al}\int_{\xi}^1 \frac{p\pa_p z(0,p)}{\mathcal G(\tilde \xi,p)} \mathcal B(\tilde \xi,p)\ d \tilde \xi,\\
    \mathcal B(\xi,p) &= \xi^\kappa  \left(\frac{\mathcal G(1,\xi p)}{\xi p}\right)^\kappa + \frac{\xi^\kappa}{1-\al}  \int_\xi^1 \xi\zeta^{-\kappa-2} \frac{p\pa_\varrho w(0, \xi p)}{\mathcal G(\zeta,\xi p/\zeta)}\mathcal A(\zeta,\frac{\xi p}{\zeta}) \ d\zeta.
\eeqa
Plugging the second identity above into the first one, we further obtain
\be\label{mathcal A final}
    \mathcal A(\xi,p) = \mathcal S(\xi,p) + \int_{\xi}^1 \int_{\tilde \xi}^1  \mathcal V(\tilde \xi, \zeta, p)  A(\zeta,\frac{\tilde \xi p}{\zeta}) \ d\zeta\ d \tilde \xi .
\ee
with 
\beqa
    \mathcal S(\xi,p)&=\left(\frac{\mathcal G(1,p)}{p}\right)^\kappa + \frac{1}{1-\al} \pa_p z(0,p) \int_{\xi}^1 \frac{p}{\mathcal G(\tilde \xi ,p)}  {\tilde \xi}^\kappa  \left(\frac{\mathcal G(1,\tilde \xi p)}{\tilde \xi p}\right)^\kappa \ d \tilde \xi,\\
    \mathcal V &=   \frac{1}{(1-\al)^2}  \zeta^{-\kappa-2}  \tilde \xi^{\kappa+1}\frac{p\pa_p z(0,p)}{\mathcal G(\tilde \xi,p)}   \frac{p\pa_\varrho w(0, \tilde \xi p)}{\mathcal G(\zeta,\tilde \xi p/\zeta)}.
\eeqa
For $1\leq i\leq n$
\be\label{papi mathcal A}
    \pa_p^i \mathcal A(\xi,p) = \pa_p^i \mathcal S(\xi,p) + \int_{\xi}^1 \int_{\tilde \xi}^1 \sum_{j=0}^{i}\binom{i}{j} \pa_p^{i-j} \mathcal V(\tilde \xi, \zeta, p) (\frac{\tilde \xi}{\zeta})^j \pa_p^j A(\zeta,\frac{\tilde \xi p}{\zeta}) \ d\zeta\ d \tilde \xi .
\ee
We first establish the coefficient bounds required. 
For the source terms, we notice that the only danger is the possibility of the degeneration of denominator. From \eqref{g(q,p)}, we observe that there exists a positive constant $ \smallc:=\smallc(\z_1(0),\w_1(0))$ such that
\[
    0<\smallc\leq \frac{\mathcal G(\xi , p)}{p}.
\]
Moreover, from \eqref{profileID} and the fact that $\mathcal G(\xi , p) \in C^{n+1}([0,p_0])$ from \eqref{inital data}, we further obtain
\[
      \sup_{0\leq \xi\leq 1, 0\leq p \leq p_0} \left| \pa_p^j\left(\frac{\mathcal G(\xi , p)}{p}\right) \right| \leq \largerc
\]
for $0\leq j\leq n$ and some positive constant $\largerc$ which  depends only on the initial data. 
It then follows that $\pa_p^i \mathcal S(\xi,p)$ is also bounded. Moreover, we have
\[
    |\pa_p^j \mathcal V(\tilde \xi,\zeta;p)| \leq \largerc \tilde \xi^\kappa \zeta^{-\kappa-1}, \ 0<\tilde \xi\leq \zeta\leq 1, \ 0\leq j\leq n.
\]
Since
\[
    \int_\xi^\zeta \tilde \xi^\kappa \zeta^{-\kappa-1} \ d\tilde \xi \leq 1-\al,
\]
after interchanging the integrals in \eqref{papi mathcal A}, induction gives
\[
    \sup_{0\leq p\leq p_0} |\pa_p^i \mathcal A(\xi,p)| \leq \largerc + \largerc \int_\xi^1  \sup_{0\leq p\leq p_0} |\pa_p^i \mathcal A(\zeta,p)|\ d\zeta.
\]
Picard iteration applied to \eqref{mathcal A final} yields a unique solution. Applying Gronwall's inequality first for $i=0$, and then inductively in \eqref{papi mathcal A}, gives the stated bounds for $\pa_p^i\mathcal A$ for $0\leq i\leq n$. For $\mathcal B$, we differentiate the second identity in \eqref{mathcal A}, and use the bounds for $\mathcal A$, and obtain
\[
    \sup_{0\leq p\leq p_0} |\pa_p^i \mathcal B(\xi,p)| \leq \largerc\xi^\kappa + \largerc\xi^\kappa \int_\xi^1 \zeta^{-\kappa-1}\ d\zeta\leq \largerc (1+\kappa^{-1}).
\]
We then choose $M_0$ sufficiently large in terms of the initial data bounds and the parameters. 

Next, we show that the solution could be extended to $\xi=0$. The first identity in \eqref{mathcal A} implies that $\pa_p^i \mathcal A$ is uniformly Lipschitz in $\xi$, and hence admits a continuous trace at $\xi=0$. For $\mathcal B$, the substitution $\zeta =\xi/s$ produces an integrand whose first $n$ derivatives in $p$ are bounded by $\largerc s^{\kappa-1}$. Since $\kappa>0$, the continuous traces of $\pa_p^i\mathcal B$ follows from the dominated convergence, uniformly in $p$.

Finally, the quantities obtained from the classical solution satisfy the same ODE system and the same data at $\xi=1$. Uniqueness on the common domain of dependence therefore proves the second assertion.
\end{proof}

We next study $(\mathcal A, \mathcal B)$ that we obtained in an expansion in terms of $p$. In what follows, we denote $[F]_m$ to be the coefficient of $p^m$ in the function $F$. 
\begin{lemma}\label{lem:5.2}
    Let $\ga\in(1,3)$, $\kappa = \frac{\al}{1-\al}$ and $(z(0,x),w(0,x))$ satisfy \eqref{inital data}. Let $(\mathcal A, \mathcal B)$ be the solution obtained  
    in Lemma \ref{lemma uniform bounds}. Then, for sufficiently small $p_0$,
    \be\label{expansion AB}
    \mathcal A(\xi,p) = \sum_{i=0}^{n-1}\mathcal A_i(\xi) p^i + O(p^{n})\ \text{ and } \ \mathcal B(\xi,p) = \sum_{i=0}^{n-1}\mathcal B_i(\xi) p^i + O(p^{n})
\ee
uniformly for $0\leq \xi \leq 1$ and $p\in[0,p_0]$. Moreover, 
\be\label{A0=xiB0}
    \mathcal A_0(\xi) = \xi \mathcal B_0(\xi),\ \ 
    \mathcal B_0(\xi) = \frac{\left(\w_1(0)-\z_1(0)\right)^{\frac{2}{\ga-1}}}{\left(\w_1(0)\xi-\z_1(0)\right)^\frac{1}{1-\al}} \xi^\frac{\al}{1-\al}>0,     \text{ for } \xi\in(0,1],
\ee 
while for $1\leq i\leq n-1$ 
\be\label{Ai-1}
     \lim_{t\to t_b} \eta_{i+1}(t) = \frac{i+1+\kappa}{{i(i+1)}(-\z_1(0))^\kappa} \mathcal A_{i}(0).
\ee
In addition, for $0\leq\xi\leq 1$ and $\mathcal A_{n-1}(0)\neq 0$,
\beqa\label{asy AiBi}  
    \pa_\xi^\ell \mathcal A_i(\xi) = O(\xi^{\kappa+1-\ell}),\ \pa_\xi^\ell \mathcal B_i(\xi)= O(\xi^{\kappa-\ell}),\ [\frac{Q}{p}]_i =O( \mathcal Q_0) \text{ for } 0\leq i\leq n-2,\ 0\leq \ell \leq n,\\
     \mathcal A_{n-1} (\xi) = 
     \mathcal A_{n-1}(0) + O(\xi),\ \mathcal B_{n-1}(\xi) =\mathcal B_{n-1}(0)+ O(\xi),\ \mathcal B_{n-1}(0)=\frac{\w_1(0)\mathcal A_{n-1}(0)}{ -\z_1(0)(1-\al)(\kappa+n-1)}\\
      \pa_\xi^\ell (\mathcal A_{n-1}(\xi)-\mathcal A_{n-1}(0)) = O(\xi^{1-\ell}),\ \pa_\xi^\ell (\mathcal B_{n-1}(\xi)-\mathcal B_{n-1}(0)) )= O(\xi^{1-\ell}),\ [\frac{Q}{p}]_{n-1} =O( \mathcal Q_0^{-\kappa}) \text{ for } 0\leq \ell\leq n, 
\eeqa
where $\mathcal Q_0$ is defined in \eqref{Q0}.
Consequently, the following expansions hold: 
\beqa\label{final expansion of mathcal AB}
    \mathcal A(\xi,p) &= \mathcal A_0(\xi) + \mathcal A_{n-1}(0)p^{n-1} + O(p\xi^{\kappa+1}+\xi p^{n-1} +p^n),\\
     \mathcal B(\xi,p) &= \mathcal B_0(\xi)  + \mathcal B_{n-1}(0)p^{n-1}+O(p\xi^{\kappa}+ \xi p^{n-1} +p^{n}).
\eeqa
\end{lemma}

\begin{proof}
First of all, \eqref{expansion AB} is a direct consequence of Lemma \ref{lemma uniform bounds}, and \eqref{final expansion of mathcal AB} is a direct consequence of the uniform expansion \eqref{expansion AB} and \eqref{asy AiBi}. Therefore, we will only show \eqref{A0=xiB0}, \eqref{Ai-1} and \eqref{asy AiBi}.
    We first study $\mathcal A_0(\xi):=\mathcal A(\xi,0)$ and $\mathcal B_0(\xi):=\mathcal B(\xi,0)$. Returning to \eqref{ode xi}, we observe that $\mathcal A_0(\xi),\mathcal B_0(\xi)$ satisfy 
\begin{align*}
\pa_\xi \mathcal A_0(\xi) &= -\frac{1}{1-\al}\frac{\z_1(0)}{\w_1(0)\xi-\z_1(0)}\mathcal B_0(\xi),\\
\xi\pa_\xi \mathcal B_0(\xi) &= \kappa \mathcal B_0(\xi) - \frac{1}{1-\al}\frac{\w_1(0)}{\w_1(0)\xi-\z_1(0)}\mathcal A_0(\xi).
\end{align*}
It is easy to check 
\[
\pa_\xi( \mathcal A_0(\xi)-\xi \mathcal B_0(\xi)) = \frac{1}{1-\al} \frac{\w_1(0)}{\w_1(0)\xi-\z_1(0)} ( \mathcal A_0(\xi)-\xi \mathcal B_0(\xi)) .
\]
Integrating this equation and using $ \mathcal A_0(1)- \mathcal B_0(1) = 0$, 
we obtain \eqref{A0=xiB0}. 

Before proving \eqref{Ai-1}, we will first justify the identification of the coefficients $\mathcal A_i(\xi)$ and $\mathcal B_i(\xi)$ obtained from Lemma \ref{lemma uniform bounds} with those of the characteristic flow $\eta$ for each $t<t_b$. To this end, we will  reconstruct the time variable and, for each $t_*<t_b$, obtain a local classical solution on $[0,t_*]$ by restricting $p$ to a sufficiently small interval. Uniqueness then identifies its Taylor coefficients with the independently continued coefficient ODEs. 
Motivated by \eqref{patQ} and \eqref{CoVt}, 
we define the time variable to be
\be\label{time variable}
    \mathtt t(\xi,p) = \frac{2}{\ga-1} \int_\xi^1 \frac{\mathcal B(s,p)}{(\mathcal G(s,p)/p)^{\kappa+1}} \ ds, \text{ for }\xi\in(0,1]
\ee
where the quotient at $p=0$ is interpreted by continuity. We first see that at $p=0$, we have
\be\label{5.20}
    \mathtt t(\xi,0) = \frac{2}{\ga-1} \int_\xi^1 \frac{\mathcal B_0(s)}{(s\w_1(0)-\z_1(0))^{\kappa+1}} \ ds \Longrightarrow \pa_\xi  \mathtt t(\xi,0) = - \frac{2}{\ga-1}\frac{\mathcal B_0(\xi)}{(\xi\w_1(0)-\z_1(0))^{\kappa+1}}<0.
\ee
We denote $ \mathcal Q_0(t)$ as the inverse of $\xi\to \mathtt t(\xi,0)$ such that $\mathcal Q_0( \mathtt t (\xi,0))=\xi$.  On the interval where the classical solution exists, uniqueness results in  
\be\label{Q0}
        \mathcal Q_0(t) = \lim_{p\to 0^+} \frac{Q(t,p)}{p}.
\ee
From \eqref{AB}, \eqref{mathcal ABG} and \eqref{A0=xiB0}, we then have
\be\label{eta1 and Q0}
    \eta_1(t) =\pa_p \eta |_{p=0} = \frac{\mathcal A_0(\mathcal Q_0(t))}{(\w_1(0)\mathcal Q_0(t) - \z_1(0))^\kappa} = \left(\frac{\w_1(0)-\z_1(0)}{\w_1(0)\mathcal Q_0(t)-\z_1(0)}\right)^{\frac{2}{\ga-1}} \mathcal Q_0(t)^\frac{1}{1-\al}.
\ee
Hence, $\mathcal Q_0(t)>0$ for $t\in[0,t_b)$ and $\mathcal Q_0(t)\to 0$ as $t\to t_b^{-}$,
the explicit formulas
\begin{align*}
    \z_1(\mathtt t(\mathcal Q_0(t),0)) &= \frac{\z_1(0)}{\eta_1(\mathtt t(\mathcal Q_0(t),0))} = \frac{\z_1(0) (\mathcal Q_0(t)\w_1(0)-\z_1(0))^\kappa}{\mathcal Q_0(t)\mathcal B_0(\mathcal Q_0(t))}
\end{align*}
remain finite for $t<t_b$ whereas $\z_1\to -\infty$ as $t\to t_b^-$. Moreover, by the uniqueness of $\z_1(t)$ and the definition of $t_b$, we have
\be\label{5.23}
    \lim_{\xi\to 0} \mathtt t(\xi,0) = t_b.
\ee
Now, we fix a $t_*<t_b$ and choose $\xi_*>0$ such that 
\[
    \mathtt t(\xi_*,0) > t_*.
\]
Since $\mathcal A_0(\xi), \mathcal B_0(\xi)>0$ on $[\xi_*,1]$, by continuity there exists $\epsilon(t_*)>0$ such that  
\[
    \mathcal A(\xi,p)>0, \ \mathcal B(\xi,p)>0,\ \mathtt t(\xi_*,p) > t_*\text{ on }[\xi_*,1]\times [0,\epsilon(t_*)].
\]
Therefore,  Lemma \ref{lemma uniform bounds} implies that
\be\label{recover t}
    \mathtt t(\xi(t,p),p) = t
\ee
uniquely defines $\xi(t,p)$ for $0\leq t\leq t_*$, $0\leq p\leq \epsilon(t_*)$. Using this inverse function, we reconstruct $Q(t,p)=p\xi(t,p)$ and recover $\eta$ from \eqref{AB}, with $\eta(t,0)=0$. By \eqref{ode xi}, we see  
that the reconstructed functions satisfy the original characteristic equations with the prescribed initial data. Their Taylor coefficients therefore agree, by uniqueness, with the independently continued coefficient ODE solutions on $[0,t_*]$. Since $t_*<t_b$ is arbitrary, this identification holds for every $t<t_b$.

We are now ready to prove \eqref{Ai-1} and \eqref{asy AiBi}. 
We first prove these statements for $i=1$. From \eqref{AB} and \eqref{mathcal ABG}, with $\xi = Q/p$, direct computation shows
\begin{align*}
    2\eta_2(t) = \frac{\mathcal A_1(\mathcal Q_0(t))}{\mathcal G_0(\mathcal Q_0(t), 0)^\kappa} - \frac{\kappa \mathcal A_0(\mathcal Q_0(t))\pa_p \mathcal G_0(\mathcal Q_0(t), 0) }{\mathcal G_0(\mathcal Q_0(t), 0)^{\kappa+1}} + \pa_p(\frac{Q(t,p)}{p})|_{p=0} \frac{d}{d\xi}\left (\frac{\mathcal A_0(\xi)}{\mathcal G_0(\xi, 0)^\kappa} \right) |_{\xi =\mathcal Q_0(t) }
\end{align*}
where $\mathcal G_0(\xi, 0) = \lim_{p\to 0} (\mathcal G(Q/p,p)/p)$.
From $Q(t,p) = p Q(t,p)/p$ and $\pa_p Q = \frac{\pa_p \eta(t,p)}{\pa_q \phi(t,Q(t,p))} = \frac{\mathcal A(Q/p,p)}{\mathcal B(Q/p,p)}$, we obtain
\be\label{ABQ}
    \pa_p (\frac{Q(t,p) }{p}) = \frac{\mathcal A(Q/p,p)-\mathcal B(Q/p,p)Q/p}{p \mathcal B(Q/p,p)}.
\ee
This implies
\be\label{[p]Q/p}
    \pa_p (\frac{Q }{p})(t,0) = \frac{\mathcal A_1(\mathcal Q_0(t))-\mathcal B_1(\mathcal Q_0(t))\mathcal Q_0(t)}{ \mathcal B_0(\mathcal Q_0(t))}.
\ee
Therefore, 
\[
        2\eta_2(t) = \frac{\mathcal A_1(\mathcal Q_0(t))}{\mathcal G_0(\mathcal Q_0(t), 0)^\kappa} - \frac{\kappa \mathcal A_0(\mathcal Q_0(t))\pa_p \mathcal G_0(\mathcal Q_0(t), 0) }{\mathcal G_0(\mathcal Q_0(t), 0)^{\kappa+1}} + \frac{\mathcal A_1(\mathcal Q_0(t))-\mathcal B_1(\mathcal Q_0(t))\mathcal Q_0(t)}{ \mathcal B_0(\mathcal Q_0(t))} \frac{d}{d\xi}\left (\frac{\mathcal A_0(\xi)}{\mathcal G_0(\xi, 0)^\kappa} \right) |_{\xi =\mathcal Q_0(t) }.
\]
By using \eqref{A0=xiB0}, we observe that
\be\label{5.24}
    \lim_{\xi\to 0} \frac{1}{\mathcal B_0(\xi)} \frac{d}{d\xi}\left (\frac{\mathcal A_0(\xi)}{\mathcal G_0(\xi, 0)^\kappa} \right) = \frac{\kappa+1}{(-\z_1(0))^\kappa}.
\ee
Hence,
\[
    \lim_{t\to t_b} \eta_2(t) = \frac{2+\kappa}{2(-\z_1(0))^\kappa} \mathcal A_1(0).
\]
We then study the asymptotic behavior of $\mathcal A_1(\xi)$ and $\mathcal B_1(\xi)$. \eqref{ode xi} implies 
\begin{align*}
     \pa_\xi \mathcal A_1(\xi) =& \frac{-\z_1(0)}{(1-\al)(\w_1(0)\xi-\z_1(0)}  \mathcal B_1(\xi) -\frac{1}{1-\al}\left(\frac{2\z_2(0)}{\w_1(0)\xi -\z_1(0)}-\frac{\z_1(0)(\w_2(0)\xi^2 -\z_2(0))}{(\w_1(0)\xi -\z_1(0))^2} \right) \mathcal B_0(\xi),\\
    \xi \pa_\xi \mathcal B_1(\xi) =& (1+\kappa)\mathcal B_1(\xi)+ \frac{-\w_1(0)}{(1-\al)(\w_1(0)\xi-\z_1(0)} \mathcal A_1(\xi) \\
    &-\frac{1}{1-\al}\left(\frac{2\w_2(0)\xi}{\w_1(0)\xi -\z_1(0)}-\frac{\w_1(0)(\w_2(0)\xi^2 -\z_2(0))}{(\w_1(0)\xi -\z_1(0))^2} \right) \mathcal A_0(\xi).
\end{align*}
Since $\mathcal B_1(\xi)$ is uniformly bounded for $\xi\in[0,1]$ from Lemma \ref{lemma uniform bounds}, we then derive from the ODE of $\mathcal A_1$
\be\label{asy A_1}
    |\mathcal A_1(\xi) - \mathcal A_1(0)|\leq M \left(\int_0^\xi |\mathcal B_1(s)| \ ds + \xi^{\kappa+1}\right) \Longrightarrow \mathcal A_1(\xi) = \mathcal A_1(0)+ O(\xi).
\ee
Plugging this asymptotic behavior in to the ode of $\mathcal B_1$, we obtain
\be\label{asy B_1}
    |\mathcal B_1(\xi)| \leq \xi^{\kappa+1}\Big( |\mathcal B_1(1)| + M \int_\xi^1 \frac{|\mathcal A_1(s)|+s^{\kappa+1}}{s^{\kappa+2}} \ ds \Big)\Longrightarrow \mathcal B_1(\xi) = \mathcal A_1(0) O(1)+ O(\xi).
\ee
Moreover, by taking the limit of $\xi\to 0$, the ODE of $\mathcal B_1(\xi)$ implies $\mathcal B_1(0) = \frac{\w_1(0)}{-\z_1(0)(1+\kappa)(1-\al)} \mathcal A_1(0)$. Moreover, we have $
    \mathcal B_0(\mathcal Q_0)[\frac{Q}{p}]_1 = \mathcal A_1(\mathcal Q_0) - \mathcal Q_0 \mathcal B_1(\mathcal Q_0)$. 
Therefore, we have shown \eqref{asy AiBi} in the case of $n=2$ since $\mathcal A_1(0)\neq 0$. 
When $n>2$, we have $\mathcal A_{1}(0)=0$.
We then use \eqref{asy B_1} to repeat the same argument of \eqref{asy A_1} and \eqref{asy B_1}, and obtain \eqref{asy AiBi} for the case $n=2$.

We now assume that  \eqref{Ai-1} and \eqref{asy AiBi} holds for $i\in\{1,\dots,j-1\}$ with $j\leq n-1$. We next prove that \eqref{Ai-1} holds for $\mathcal A_{j}$. 
By using the induction assumption and Proposition \ref{prop: expansion eta}, for $0\leq i\leq j-1$, we have $\mathcal A_i(0)=0$. 
Together with \eqref{ABQ}, we have 
\be\label{5.27}
j\mathcal B_0(\mathcal Q_0)[\frac{Q}{p}]_j = \mathcal A_j(\mathcal Q_0) -  \mathcal Q_0\mathcal B_j(\mathcal Q_0) + O(\mathcal Q_0^{\kappa+1}).
\ee
Therefore,
\be\label{Aj B0}
   \mathcal A_j(0) = j \lim_{t\to t_b} \left(\mathcal B_0(\mathcal Q_0)[\frac{Q}{p}]_j \right).
\ee
Using these asymptotics, \eqref{AB} and \eqref{mathcal ABG} imply
\begin{align*}
    (j+1)\eta_{j+1}(t) 
    =& \frac{\mathcal A_j(\mathcal Q_0(t))}{\mathcal G_0(\mathcal Q_0(t), 0)^\kappa} + \left(\mathcal B_0(\mathcal Q_0)[\frac{Q}{p}]_j \right) \left( \frac{1}{\mathcal B_0(\xi)}\frac{d}{d\xi}\left (\frac{\mathcal A_0(\xi)}{\mathcal G_0(\xi, 0)^\kappa} \right) \right|_{\xi =\mathcal Q_0(t) } +O(\mathcal Q_0^{\kappa+1}).
\end{align*}
By taking $t\to t_b$ and use \eqref{5.24}, we deduce \eqref{Ai-1} at index $j$. 
We now establish \eqref{asy AiBi} at the same index. By \eqref{ode xi} and the lower-index estimates,
\beqa\label{ode ABj}
     \xi\pa_\xi \mathcal A_j(\xi) &= \frac{-\z_1(0)}{(1-\al)(\w_1(0)\xi-\z_1(0)} \xi \mathcal B_j(\xi) +O(\xi^{1+\kappa}),\\
    \xi \pa_\xi \mathcal B_j(\xi) &= (j+\kappa)\mathcal B_j(\xi)+ \frac{-\w_1(0)}{(1-\al)(\w_1(0)\xi-\z_1(0)}  \mathcal A_j(\xi) +O(\xi^{1+\kappa}).
\eeqa
By taking $\xi\to 0$, the second equation gives
\be\label{Bn-1}
    \mathcal B_{j}(0) = \frac{\w_1(0)}{(j+\kappa)(1-\al)(-\z_1(0))}  \mathcal A_{j}(0).
\ee
{For $j\le n-2$, Lemma \ref{lemma uniform bounds} gives $\mathcal B_j(\xi) =O(1)$. Since $\mathcal A_{j}(0)=0$ from \eqref{Ai-1} and Proposition \ref{prop: expansion eta}, the first equation in \eqref{ode ABj} yields $\mathcal A_j = O(\xi)$. Substituting this estimate into the second equation, we obtain $\mathcal B_j(\xi) = O(\xi^{\min\{1,\kappa\}})$. If $\kappa\leq 1$, this gives $\mathcal B_j = O(\xi^\kappa)$ and return to the equation for $\mathcal A_j$ yields $\mathcal A_j = O(\xi^{1+\kappa})$. If $1<\kappa$, we then have $\mathcal B_j = O(\xi)$, which improves the estimate for $\mathcal A_j = O(\xi^{2})$. Substituting this improved estimate into the equation for $\mathcal B_j$ gives $\mathcal B_j=O(\xi^{\min\{2,\kappa\}})$. Repeating this argument increases the decay exponent by one at each step until it reaches $\kappa$. Thus, after finite many iterations,  $ \mathcal B_j(\xi) = O(\xi^\kappa)$ and $\mathcal A_j(\xi)=O(\xi^{1+\kappa})$. Differentiating \eqref{ode ABj} inductively, we further obtain
\[
 \pa_\xi^\ell \mathcal A_j(\xi)=O(\xi^{\kappa+1-\ell}),
\quad
 \pa_\xi^\ell  \mathcal B_j(\xi)=O(\xi^{\kappa-\ell}),\qquad 0\leq \ell \leq n,\ 0 \leq j \leq n-2.
\]
Together with \eqref{5.27}, these estimates also yield asymptotic behavior of $[\frac{Q}{p}]_j$ stated in \eqref{asy AiBi}. 
For $j=n-1$, $\mathcal A_{n-1}(0)\neq 0$, \eqref{Bn-1}, and \eqref{ode ABj} give the corresponding estimates in \eqref{asy AiBi}.}
\end{proof}
Using the expansion \eqref{final expansion of mathcal AB}, we now determine the maximal classical
existence time $T$ and the location of the first gradient blowup. We distinguish two cases according to the sign of $\mathcal A_{n-1}(0)$, beginning with the case $\mathcal A_{n-1}(0)<0$.
\begin{proposition}\label{Prop: T<tb}
    Let $\gamma\in(1,3)$ and $(z(0,x),w(0,x))$ satisfy \eqref{inital data} with $\z_n(0)-\mathtt q_n<0$. Assume that the corresponding
classical solution to (1.5) has maximal existence interval $[0,T)$ in the local characteristic domain $\mathcal D^T_p$ (see \eqref{DpT}) under consideration.
Then, for sufficiently small $p_0>0$, we have $T<t_b$ with \eqref{eta <0} and \eqref{phi <0} hold.
\end{proposition}
\begin{proof}
From \eqref{AB} and \eqref{mathcal ABG}, it suffices to show that for the first vanishing time of $\mathcal A$ is strictly less than $t_b$ at an interior point while $\mathcal B$ stays positive up to this time.
 By using \eqref{asy eta_n}, \eqref{Ai-1}, and \eqref{final expansion of mathcal AB}, $\z_n(0)-\mathtt q_n<0$ implies $\mathcal A_{n-1}(0)<0$. Next, from \eqref{final expansion of mathcal AB}, for $p_0$ sufficiently, we have 
    \[
    \mathcal A(0,p) = \mathcal A_{n-1}(0)p^{n-1} + O(p^n) <0\ \text{ for } p\in(0,p_0].
    \]
 On the other hand, we have $\mathcal A(1,p)>0$ for all $p\in [0,p_0 ]$. Therefore, for each $p\in(0,p_0]$, $\mathcal A(\xi,p)$ has first zero at $\xi_*(p)>0$. Since $\xi_*(p)\to 0$ as $p\to 0$ and $\mathcal A_0(\xi)>0$ for any $\xi\in(0,1]$. At $\xi =\xi_*(p)$, \eqref{final expansion of mathcal AB} and $\mathcal A(\xi_*(p) , p)=0$ implies
    \[
        \mathcal A_0(\xi_*(p) ) = |\mathcal A_{n-1}(0)|p^{n-1} + O(p\xi_*(p)^{\kappa+1}+(\xi_*(p)+p) p^{n-1} ).
    \]
    Then, \eqref{A0=xiB0} implies 
    \be\label{5.33}
    m p^{n-1}\leq \xi_*(p)^{\kappa+1}\leq M p^{n-1}
    \ee
    for some positive constant $m$ and $M$, and $p_0$ sufficiently small. Then, \eqref{final expansion of mathcal AB} yields
    \[
      0<m\xi_*(p)^{\kappa}\leq  \mathcal B(\xi_*(p),p).
    \] In fact, we can obtain a positive lower bound for $\mathcal B$ for $\xi\ge \xi_*(p)$. From \eqref{final expansion of mathcal AB} and $mp^{n-1} \le \xi^{\kappa+1} $ by \eqref{5.33}, we have  
    \[
    m\xi^{\kappa} - C(p \xi^\kappa + \xi^{\kappa+1})  \leq  \mathcal B(\xi,p) 
    \]
    for sufficiently small $\xi$ and $p_0$. For $0<\xi_0\le \xi\le 1$ in a compact interval, the positivity of $\mathcal B$ follows by continuity from $\mathcal B_0>0$ by choosing $p_0$ smaller if necessary. 

    In what follows, we claim that the first blowup occurs at its right endpoint of our characteristic interval. 
Using \eqref{ode xi} and \eqref{time variable}, we obtain
    \be\label{5.34}
    p\pa_p \mathtt t(\xi,p) = \frac{2}{\ga-1} \frac{\mathcal A(\xi,p)-\xi\mathcal B(\xi,p)}{(\mathcal G(\xi,p)/p)^{\kappa+1}}.
    \ee
    We then have 
    \[
    \mathtt t(\xi,p) =\mathtt t(\xi,0) + \frac{2\mathcal A_{n-1}(0)}{(n-1)(\ga-1)(-\z_1(0))^{1+\kappa}} p^{n-1} + O(p\xi^{1+\kappa}+\xi p^{n-1}+p^n). 
    \]
    \eqref{5.20} and \eqref{5.23} implies that $\mathtt t(\xi,0)\leq t_b$ for $\xi\in[0,1]$. Then, by using \eqref{5.33}, for $p_0$ sufficiently small, we could bound
    \[
    \mathtt t(\xi_*(p),p) \leq t_b - \smallc p^{n-1}\in (0, t_b) \text{ for }p\in (0,p_0].
    \]
    Now, \eqref{ode xi} gives $\pa_\xi \mathcal A(\xi_*(p),p) >0$. Therefore, the implicit function theorem yields 
    \[
   \pa_p \xi_*(p) = -\frac{\pa_p \mathcal A(\xi_*(p),p)}{\pa_\xi \mathcal A(\xi_*(p),p)} =  -\frac{
(n-1)\mathcal A_{n-1}(0)p^{n-2}
+O((\xi_*(p)+p)p^{n-2}}{\pa_\xi \mathcal A(\xi_*(p),p)}>0
    \] 
    By using $\mathcal A(\xi_*(p), p)=0$ and \eqref{5.34}, we then have $\mathtt t(\xi_*(p),p)$ satisfies
    $
        \pa_p \mathtt t(\xi_*(p),p) = \frac{\xi_*(p)}{p}\pa_\xi \mathtt t(\xi_*(p),p).
    $
    Together with \eqref{time variable}, the total $p$ derivative is given by 
    \[
    \frac{d}{dp}\mathtt t(\xi_*(p),p) = (\pa_p \xi_*(p) +\frac{\xi_*(p)}{p})\pa_\xi \mathtt t(\xi_*(p),p)=-\frac{2}{\ga-1}(\pa_p \xi_*(p) +\frac{\xi_*(p)}{p}) \frac{\mathcal B(\xi_*(p),p)}{(\mathcal G(\xi_*(p),p)/p)^{\kappa+1}} <0.
    \]
    Therefore, for the local characteristic domain $\mathcal D^T_p$, the first vanishing point of $\pa_p \eta$ is $\big(\mathtt t(\xi_*(p_0),p_0),p_0\big)$.
\end{proof}

We next consider the case $\mathcal A_{n-1}(0)>0$ and show that the solution remains classical until $t_b$, when gradient blowup first occurs at the vacuum boundary.
\begin{proposition}\label{blowup point}
    Let $\gamma\in(1,3)$ and $(z(0,x),w(0,x))$ satisfy \eqref{inital data} with $\z_n(0)-\mathtt q_n>0$. Assume that the corresponding classical solution to (1.5) has maximal existence interval $[0,T)$,
where $T\in(0,t_b]$. Then, for sufficiently small $p_0>0$, we have
$T=t_b$, and the first gradient blowup occurs at $(t,x)=(t_b,0)$. 
\end{proposition}
\begin{proof} 
    By using \eqref{asy eta_n}, \eqref{Ai-1}, and \eqref{final expansion of mathcal AB}, $\z_n(0)-\mathtt q_n>0$ implies $\mathcal A_{n-1}(0)>0$. Then, for $p_0$  sufficiently small,
\[
    \frac{1}{2}\mathcal A_{n-1}(0) p^{n-1} \leq \mathcal A(0,p) \leq 2\mathcal A_{n-1}(0) p^{n-1}.
\]
By the continuity, we see that there exists a $\sigma_1$ sufficiently small such that for $0\leq \xi\leq \sigma_1$, we have
\[
    \frac{1}{2}\mathcal A_{n-1}(0)  \leq \mathcal A_{n-1}(\xi) \leq 2\mathcal A_{n-1}(0) .
\]
For $\sigma_1\leq \xi\leq 1$, by using \eqref{A0=xiB0}, we see that 
\[
        m\sigma_1^{\frac{1}{1-\al}}\leq \mathcal A_0(\xi)
\]
for some positive constant $m$.
Then, \eqref{final expansion of mathcal AB} gives
\[
|\mathcal A(\xi,p)-\mathcal A_0(\xi)|\leq M (p^{n-1}+p\xi^{\kappa+1}).
\]
We then choose
\[
    Mp_0 \leq \frac{m}{2}\sigma_1^{\frac{1}{1-\al}},\qquad \mathcal A_{n-1}(0)p_0^{n-1} \leq \sigma_1^{\frac{1}{1-\al}},
\]
this yields
\[
      \frac{m}{4}(\mathcal A_{n-1}(0) p^{n-1} + \xi^{\frac{1}{1-\al}})\leq \mathcal A(\xi, p)  \leq 4m(\mathcal A_{n-1}(0) p^{n-1} + \xi^{\frac{1}{1-\al}}).
\] 
To study the lower bound of $\mathcal B$, we now restrict to the physical curve $\xi = \frac{Q(t,p)}{p}$ since we do not have a positive sign condition of the next order as in $\mathcal A$. We first derive the upper bound of $\mathcal B$.
By using \eqref{final expansion of mathcal AB} and \eqref{A0=xiB0}, for sufficiently small $p_0$, 
\[
     \mathcal B(\xi,p) \leq M(\xi^\frac{\al}{1-\al}+p^{n-1}) \qquad\text{ for } (\xi,p) \in [0,1] \times [0,p_0] 
\]
for some positive constant $M$. Therefore, 
\[
    \pa_p Q(t,p) = \frac{\mathcal A(Q(t,p)/p,p)}{\mathcal B(Q(t,p)/p,p)} \geq \frac{m}{4M} \frac{ p^{n-1} }{(Q(t,p)/p)^\frac{\al}{1-\al}+p^{n-1}}.
\]
We now claim that $\sigma_2p^{(n-1)(1-\al)+1} \leq Q(t,p)$ for some positive and sufficiently small constant $\sigma_2$. We first check that $Q(t,p) = \mathcal Q_0(t)p+o(p)$. Therefore, for $p$  sufficiently small, $Q$ lies above the the curve. 
Next, we check that
\begin{align*}
    &\pa_p Q(t,p)|_{Q(t,p) = \sigma_2p^{(n-1)(1-\al)+1}} -((n-1)(1-\al)+1)\sigma_2p^{(n-1)(1-\al)} \\
    \geq & \Big(\frac{m}{4M}\frac{ 1 }{\sigma_2 ^\frac{\al}{1-\al} +p^{(n-1)(1-\al)}} -  ((n-1)(1-\al)+1)\sigma_2\Big)p^{(n-1)(1-\al)}>0
\end{align*}
by choosing $\sigma_2$ sufficiently small. This completes the proof of $Q(t,p) \geq \sigma_2p^{(n-1)(1-\al)+1}$. Together with \eqref{final expansion of mathcal AB}, we then obtain the lower bound of $\mathcal B$
\[
     \mathcal B(\frac{Q(t,p)}{p},p) \geq m\left((\frac{Q(t,p)}{p})^{\frac{\al}{1-\al}}-p^{n-1} \right) \geq  \frac{m}{2} (\frac{Q(t,p)}{p})^{\frac{\al}{1-\al}}+\Big(\frac{m}{2}\sigma_2^{\kappa(\kappa+1)}  - p^{(n-1)(1-\al)} \Big) p^{(n-1)\al}
\]
where we choose $p_0$ sufficiently small to have $\frac{m}{2}\sigma_2^{\kappa(\kappa+1)}  - p^{(n-1)(1-\al)}>0$.
For $t<T$, we deduce 
that with $\xi = Q(t,p)/p$, the estimates for $\mathcal A$ and $\mathcal B$ give quantitative  lower bounds for both characteristic Jacobians. Indeed, we have $\mathcal A(Q(t,p)/p,p)\gtrsim  (\frac{Q(t,p)}{p})^{\frac{1}{1-\al}} + p^{n-1}$ and $\mathcal B(Q(t,p)/p,p)\gtrsim  (\frac{Q(t,p)}{p})^{\frac{\al}{1-\al}}+p^{(n-1)\al}$ after choosing $p_0$ sufficiently small. By using \eqref{AB}, \eqref{mathcal ABG} and the fact that $\sigma_2p^{(n-1)(1-\al)+1} \leq Q(t,p)$, we first conclude that the gradient blowup can only happen on the boundary $x=0$. Moreover, the boundary traces satisfy $\mathcal A( \mathcal Q_0(t) , 0) \gtrsim \mathcal Q_0(t)^{\kappa+1 }$ and $\mathcal B (\mathcal Q_0(t), 0 ) \gtrsim \mathcal Q_0(t)^\kappa$  and hence remains positive for $t<t_b$ (cf. \eqref{Q0} and \eqref{eta1 and Q0}), while upper bounds of $\mathcal A$ and $\mathcal B$ imply $\mathcal A(0,0)=\mathcal B(0,0)=0$.  
To prove $T=t_b$, suppose $T< t_b$ and choose $t_*\in (T,t_b)$. By the local reconstruction obtained in Lemma \ref{lem:5.2}, the solution extends classically to $t_*$ in a sufficiently small neighborhood of $p=0$. On the remaining region, the above estimates give uniform positive lower bounds for both characteristic Jacobians, so the standard continuation criterion extends the solution beyond $T$. By uniqueness, these extensions agree on their overlap, contradicting the maximality of $T$. Hence $T=t_b$ and the claimed boundary gradient blowup follows.  
\end{proof}

We next estimate the remainder in the expansion \eqref{expansion of eta}. To this end, we first establish upper and lower bounds for $Q(t,p)$.

\begin{proposition}\label{lemma Q/p}
Let $\gamma\in(1,3)$ and $(z(0,x),w(0,x))$ satisfy \eqref{inital data} with $\z_n(0)-\mathtt q_n>0$. For $t<t_b$ and $p\in[0,p_0]$, we have 
\[
   C_1((t_b-t)+p^{n-1})\leq \left(\frac{Q(t,p)}{p}\right)^{\frac{1}{1-\al}} \leq  C_2((t_b-t)+p^{n-1})
\]
for some positive constants $C_1$ and $C_2$. Moreover,
\[
    Q(t_b,p) =C_3 p^{1+(n-1)(1-\al)}+o( p^{1+(n-1)(1-\al)})
\]
for some positive constant $C_3$.
\end{proposition}
\begin{proof}
We first notice that the second equation in \eqref{ode xi} could be rewrite to be 
\[
p\partial_p\left(\mathcal B(\xi,p)\left(\dfrac{w(0,\xi p)-z(0,p)}p\right)^{-\kappa-1}\right)=\partial_\xi\left((\xi\mathcal B(\xi,p)-\mathcal A(\xi,p))\left(\dfrac{w(0,\xi p)-z(0,p)}p\right)^{-\kappa-1}\right).
\]
Then integrating over $\xi\in[0,1]$ and using \eqref{mathcal AB id}, we obtain
\[
\pa_p\int_0^1 \mathcal B(\xi,p)\left(\dfrac{w(0,\xi p)-z(0,p)}p\right)^{-\kappa-1} \ d\xi =p^{-1} \mathcal A(0,p) (\frac{-z(0,p)}{p})^{-\kappa-1}.
\]
We integrate over $p$ and further obtain
\beqa\label{4.38}
\int_0^1 \mathcal B(\xi,p)\left(\dfrac{w(0,\xi p)-z(0,p)}p\right)^{-\kappa-1} \ d\xi =&\int_0^1 \left(\mathcal B_0(\xi)\left(\w_1(0)\xi-\z_1(0)\right)^{-\kappa-1}\right) \ d\xi \\
&+ \int_0^p s^{-1} \mathcal A(0,s) (\frac{-z(0,s)}{s})^{-\kappa-1} \ ds.
\eeqa
Recall from \eqref{time variable} and \eqref{recover t},
\[
    t = \frac{2}{\ga-1} \int_{Q(t,p)/p}^1 \mathcal B(s,p) \left(\frac{w(0,sp)-z(0,p)}{p}\right)^{-\kappa-1} \ ds =  \frac{2}{\ga-1} \int_{\mathcal Q_0(t)}^1 \mathcal B_0(s) \left(\w_1(0)s-\z_1(0)\right)^{-\kappa-1} \ ds.
\]
Then, \eqref{4.38} is equivalent to 
\beqa\label{4.39}
\int_0^\xi \mathcal B(\xi,p)\left(\dfrac{w(0,\xi p)-z(0,p)}p\right)^{-\kappa-1} \ d\xi =&\int_0^{\mathcal Q_0(t)} \left(\mathcal B_0(\xi)\left(\w_1(0)\xi-\z_1(0)\right)^{-\kappa-1}\right) \ d\xi \\
&+ \int_0^p s^{-1} \mathcal A(0,s) (\frac{-z(0,s)}{s})^{-\kappa-1} \ ds.
\eeqa
On the other hand, \eqref{final expansion of mathcal AB} implies 
\[
    \int_0^p s^{-1} \mathcal A(0,s) (\frac{-z(0,s)}{s})^{-\kappa-1} \ ds =\frac{\mathcal A_{n-1}(0)}{(n-1)(-\z_1(0))^{\kappa+1}}p^{n-1}+ O(p^{n})>0
\]
for $p_0$ sufficiently small.
Next, \eqref{final expansion of mathcal AB} gives
\begin{align*}
    \int_0^\xi \mathcal B(\tilde\xi,p)\left(\dfrac{w(0,\tilde\xi p)-z(0,p)}p\right)^{-\kappa-1} \ d\tilde\xi 
    = M \xi^{\kappa+1}+O(p\xi^{\kappa+1}+ \xi p^{n-1} ).
\end{align*}
Lastly, \eqref{A0=xiB0} establish that
\[
    \int_0^{\mathcal Q_0(t)} \mathcal B_0(\xi)\left(\w_1(0)\xi-\z_1(0)\right)^{-\kappa-1} \ d\xi = \mathcal Q_0(t)^{\kappa+1} O(1)
\]
where this $O(1)$ is bounded above and below by a positive constant.  
Substituting the preceding estimates into \eqref{4.39}, we obtain
\[
    M \xi^{\kappa+1} + O(p\xi^{\kappa+1}+ \xi p^{n-1} ) = \mathcal Q_0(t)^{\kappa+1} O(1) +\frac{\mathcal A_{n-1}(0)}{(n-1)(-\z_1(0))^{\kappa+1}}p^{n-1}+ O(p^{n}).
\]
By \eqref{eta1 and Q0}, we have $m(t_b-t)^{1-\al}\leq \mathcal Q_0(t) \leq M (t_b-t)^{1-\al}$. Taking $\xi= Q(t,p)/p$ in the preceding expansion and choosing $p_0$ sufficiently small yields the first inequality. For the second inequality, we evaluate the same expansion at $t=t_b$ with $\xi=Q(t,p)/p$. Since $\mathcal Q_0(t_b)=0$ by \eqref{eta1 and Q0}. The term $\mathcal Q_0(t)^{\kappa+1}O(1)$ vanishes, and the second inequality follows. This completes the proof.
\end{proof}

\begin{lemma}\label{lemma remainder}
Let $\gamma\in(1,3)$ and $(z(0,x),w(0,x))$ satisfy \eqref{inital data} with $\z_n(0)-\mathtt q_n>0$. Denote 
$$\mathfrak b= \min\left\{1,(n-1)(1-\alpha)\right\}.$$ 
Then, there exists $M>0$, independent of $t\in[0,t_b)$, such that
   \be\label{remainder of etap}
|\eta_p(t,p)-\sum_{i=1}^{n}i\eta_i(t)p^{i-1}|
\leq Mp^{n-1+\mathfrak b},
\qquad 0\le p\le p_0.
\ee
Consequently,
\be\label{remainder of eta}
|\eta(t,p)-\sum_{i=1}^{n}\eta_i(t)p^i|
\leq Mp^{n+\mathfrak b}.\ee
\end{lemma}

\begin{proof}
Since the estimation \eqref{remainder of eta} follows by integrating \eqref{remainder of etap}, it suffices to prove \eqref{remainder of etap}. The strategy is to study the $n$-the order $p$-derivatives of $\pa_p\eta$.
Recall from \eqref{AB} and \eqref{mathcal ABG}, we have
\[
 \pa_p\eta(t,p)=\mathcal A(\xi,p)  \left(\frac{p}{\mathcal G(\xi,p)}\right)^{\kappa}\Big |_{\xi=\frac{Q(t,p)}{p}}.
\]
Then, along $\xi=\frac{Q(t,p)}{p}$, \eqref{ABQ} implies that the total $p$ derivative is given by
\[ 
    D_p= \pa_p +  \frac{\mathcal A(\xi,p)-\mathcal B(\xi,p)\xi}{p \mathcal B(\xi,p)} \pa_\xi.
\]
Now, our goal is to estimate 
\[
    \pa_p^{n+1}\eta =\left(D_p^n \left( \mathcal A(\xi,p)  \left(\frac{g(\xi,p)}{p}\right)^{-\kappa}\right) \right)\Big |_{\xi=\frac{Q(t,p)}{p}}.
\]
This requires the estimates for $\pa_p^j \pa_\xi^\ell \mathcal A$ and $\pa_p^j \pa_\xi^\ell\mathcal B$ for $0\leq j+\ell\leq n$. From \eqref{ode xi}, we observe that
\[
    \xi\pa_\xi \left( \mathcal B - \sum_{i=0}^{n-1} \mathcal B_i(\xi)p^i\right) = (\kappa+p\pa_p) \left( \mathcal B - \sum_{i=0}^{n-1} \mathcal B_i(\xi)p^i\right) -\frac{1}{1-\al} \left( \frac{p\pa_x w(0,\xi p)}{\mathcal G(\xi,p)} \mathcal A-\sum_{i=0}^{n-1}[(\frac{p\pa_x w(0,\xi p)}{\mathcal G(\xi,p)} \mathcal A]_ip^i \right).
\]
Since $\xi\pa_\xi$ commutes with $p\pa_p$, this remainder equation  leads to 
$    \left|\pa_p^j \left( (\xi\pa_\xi)^\ell \left( \mathcal B - \sum_{i=0}^{n-1} \mathcal B_i(\xi)p^i\right)\right)\right| = O(p^{n-j}) $, by induction on $\ell$,  where Taylor’s formula for the initial data in $C^{n+1}$ provide the corresponding coefficient remainder bounds. Similarly, we obtain $    \left|\pa_p^j \left( (\xi\pa_\xi)^\ell \left( \mathcal A - \sum_{i=0}^{n-1} \mathcal A_i(\xi)p^i\right)\right)\right| = O(p^{n-j}) $. Now from  $\partial_\xi^\ell=\xi^{-\ell}\prod_{s=0}^{\ell-1}(\xi\partial_\xi-s)$, 
we obtain 
\be\label{5.39}
     \left |\pa_p^j \pa_\xi^\ell \left( \mathcal A - \sum_{i=0}^{n-1} \mathcal A_i(\xi)p^i\right) \right|+ \left |\pa_p^j \pa_\xi^\ell \left( \mathcal B - \sum_{i=0}^{n-1} \mathcal B_i(\xi)p^i\right) \right|= O(p^{n-j}\xi^{-\ell}), \  0\leq j+\ell\leq n.
\ee
Also, from Lemma \ref{lemma Q/p}, as for the physical regime, we only consider 
\be\label{physical domain}
p\le M\xi^\frac{\kappa+1}{n-1},
\qquad
m\xi^\kappa\le\mathcal B(\xi,p)\le M\xi^\kappa.
\ee
In what follows, 
we will estimate some important terms by isolating its leading order and within physical domain. First of all, the boundedness of $\pa_p^j \pa_\xi^\ell (\mathcal G/p)^{-\kappa}$ from \eqref{mathcal ABG}, \eqref{A0=xiB0}, \eqref{asy AiBi},  \eqref{5.39} and \eqref{physical domain} yields that, for $1\leq j+\ell\leq n$,
\begin{align*}
     &\left |\pa_p^j \pa_\xi^\ell \left( \mathcal A(\xi,p)  \left(\frac{\mathcal G(\xi,p)}{p}\right)^{-\kappa}- \frac{\mathcal A_0(\xi)}{(\w_1(0)\xi-\z_1(0))^\kappa} - \frac{\mathcal A_{n-1}(0)}{(-\z_1(0))^\kappa}p^{n-1} \right) \right|\\ \leq& M (p^{n-1-j}\xi^{1-\ell} + p^{n-j}\xi^{-\ell} ) 
     \leq M(\xi^{\kappa+1-j\frac{1+\kappa}{n-1}+1-\ell} + \xi^{\kappa+1+(1-j)\frac{1+\kappa}{n-1}-\ell})
    \leq  M \xi^{\kappa+1+\frac{\kappa+1}{n-1}(\mathtt b-j)-\ell}.
\end{align*}
Next, for $j+\ell\leq n-1$,
\begin{align*}
&\left |\pa_p^j \pa_\xi^\ell \left( \frac{\mathcal A(\xi,p)-\xi \mathcal B(\xi,p)}{p }\right) - \mathcal A_{n-1}(0)p^{n-2}\right|\\
=& \left| \pa_p^j \pa_\xi^\ell \left(\sum_{i=1}^{n-2} (\mathcal  A_i(\xi)-\xi\mathcal B_i(\xi))p^{i-1} + \Big(\mathcal  A_{n-1}(\xi)-\mathcal A_{n-1}(0)-\xi\mathcal B_{n-1}(\xi)\Big)p^{n-2} + O(p^{n-1})\right)\right| \\
\leq & M \xi^{\kappa+1+\frac{\kappa+1}{n-1}(\mathtt b-1-j)-\ell}.
\end{align*}
Then, by using \eqref{asy AiBi}, \eqref{5.39} and \eqref{physical domain}, the Leibniz’s rule gives
\[
\left |\pa_p^j \pa_\xi^\ell \left( \frac{\mathcal A(\xi,p)-\xi \mathcal B(\xi,p)}{p\mathcal B(\xi,p) } \right) \right| \leq M \xi^{1-\frac{\kappa+1}{n-1}(j+1)-\ell}.
\]
We are now ready to analyze $D_p^n ( \mathcal A(\xi,p)  (\frac{g(\xi,p)}{p})^{-\kappa}) $. When only one $D_p$ is applied, by using \eqref{ode xi}, we see that
\begin{align}
    &D_p  \left( \mathcal A(\xi,p)  \left(\frac{g(\xi,p)}{p}\right)^{-\kappa}\right) \nonumber\\ =& \pa_p  \left( \mathcal A(\xi,p)  \left(\frac{g(\xi,p)}{p}\right)^{-\kappa}\right) + \frac{\mathcal A(\xi,p)-\mathcal B(\xi,p)\xi}{p \mathcal B(\xi,p)} \pa_\xi \left( \mathcal A(\xi,p)  \left(\frac{g(\xi,p)}{p}\right)^{-\kappa}\right) \nonumber \\
    =& \pa_p  \left( \mathcal A(\xi,p)  \left(\frac{g(\xi,p)}{p}\right)^{-\kappa}\right)  - \left(\frac{g(\xi,p)}{p}\right)^{-\kappa-1} \left( (\kappa+1)\pa_p z(0,p) + \kappa \pa_q w(0,\xi p)\frac{\mathcal A}{\mathcal B}\right) \frac{\mathcal A-\xi \mathcal B}{p}\nonumber\\
   =& \frac{(n+\kappa)\mathcal A_{n-1}(0)}{(-\z_1(0))^\kappa}p^{n-2} + O(\xi^{\kappa+1}+\xi p^{n-2}+p^{n-1}).\nonumber
\end{align}
Consequently, together with \eqref{5.39}, we obtain
\[
     \pa_p^j\pa_\xi^\ell   \left( D_p\left(\mathcal A(\xi,p) ( \frac{g(\xi,p)}{p})^{-\kappa}\right)-\frac{(n+\kappa)\mathcal A_{n-1}(0)}{(-\z_1(0))^\kappa}p^{n-2}\right) = O(\xi^{\kappa+1+\frac{\kappa+1}{n-1}(\mathtt b -1-j)-\ell}), \ j+\ell\leq n-1.
\]
By the mixed-derivative estimates and Leibniz's rule we see that inductively each application of $D_p$ lowers the $\xi$-power by $\frac{\kappa+1}{n-1}$. Applying $D_p^{n-1}$ to the above expansion of $D_p  \left( \mathcal A(\xi,p)  \left(\frac{g(\xi,p)}{p}\right)^{-\kappa}\right)$ and using $D_p^{n-1} p^{n-2}=0$,  we obtain  
\[
\left |D_p^n \left( \mathcal A(\xi,p)  \left(\frac{\mathcal G(\xi,p)}{p}\right)^{-\kappa}\right)\right | \leq  M \xi^{\frac{\kappa+1}{n-1}(\mathtt b-1)}\Longrightarrow |\pa_p^{n+1}\eta(t,p)| \leq  M \left(\frac{Q(t,p)}{p}\right)^{\frac{\kappa+1}{n-1}(\mathtt b-1)}.
\]
Proposition \ref{lemma Q/p} and $0<\mathtt b\le 1$ lead to  $|\pa_p^{n+1}\eta(t,p)|\lesssim ( (t_b-t) + p^{n-1})^{\frac{\mathtt b-1}{n-1}} \lesssim p^{\mathtt b-1}$ for $p>0$, which is integrable in $p$  since $\mathtt b>0$. Now Taylor’s remainder formula gives 
\[
    \left|\pa_p\eta(t,p) -\sum_{i=1}^n i \eta_i(t)p^{i-1}  \right| \leq \frac{1}{(n-1)!}\int_0^p (p-s)^{n-1} |\pa_p^{n+1}\eta(t,s)| \ ds \leq M p^{n-1+\mathtt b}, 
\]
which  completes the proof. 
\end{proof}

\section{Behavior of $z$ and $w$ near $(t_b,0)$} \label{sec6} 
In Section \ref{sec5}, we have shown that the classical solution exists in $t\in[0,t_b)$. In this section, we study the behavior of the solution near the first gradient blowup point $(t_b,0)$ in the case of $\z_n(0)-\mathtt q_n>0$. 
\begin{theorem}\label{thm w}
    Let $\gamma\in(1,3)$ and $(z(0,x),w(0,x))$ satisfy \eqref{inital data} with $\z_n(0)-\mathtt q_n>0$. Then, at $t=t_b$, the asymptotic formulas \eqref{phi asy} and \eqref{w asy} hold for $\phi$ and $w$, respectively.
\end{theorem}

\begin{proof}
By using \eqref{def Q(t,p)}, we have
\[
        \phi(t_b,Q(t_b,p)) = \eta (t_b,p) = (\frac{\ga+1}{4})^{n+1} (\z_n(0)-\mathtt q_n)\mathcal K (-\z_1(0))^{n} p^n + O(p^{n+\mathtt b}).
\]
Denoting $q=Q(t_b,p)$ and using Proposition \ref{lemma Q/p}, we conclude 
    \[
\phi(t_b,q)= M q^{\frac{1}{1-\alpha\mu}}+ O(q^{\min\{\frac{1+\mu(1-\al)}{1-\al\mu},\frac{2-\mu}{1-\al\mu}\}})
\]
where $M$ depends on the initial data \eqref{inital data} and $\ga$.
Consequently, we have 
\[
    w(t_b,x) = w(0,\phi_{t_b}^{-1}(x)) = \w_1(0)M^{-(1-\al\mu)} x^{1-\al\mu} +o(x^{1-\al\mu}). 
\]
\end{proof}

The analysis of Section 2 suggests that the solution exhibits self-similar behavior near the blowup point. 
Before proceeding further, 
we state some properties of the self-similar solution $(\bar z_\mu, 0)$ 
constructed in \cite{JLN2025} with $\mu = \frac{n-1}{n}$.

\begin{proposition}\label{prop bar z}
    The exact self-similar solution $\bar z_\mu$ constructed in \cite{JLN2025} with $\mu = \frac{n-1}{n}$ satisfies 
    \begin{enumerate}
  \item $\bar z_\mu(y)=-\frac{4\mu}{\gamma+1}y+c_1y^n+ O\left(y^{2n-1}\right)$ for $0\leq y\leq\delta$; 
    \item    $\bar z_\mu(y) = -c_\delta y^{1-\mu} + o\!\left(y^{1-\mu}\right)$,  for $ y \geq \delta$;
    \item    $|\bar z_\mu (y)| \lesssim y^{\frac{1}{n}}$, for $y\in[0,\infty)$;
      \item $\frac{4\mu}{(\ga+1)} y = -\bar z_\mu (y)+(\frac{1}{2K})^{n-1}\left (-\bar z_\mu(y)\right )^n$
    \end{enumerate}
    where $\delta$ is a sufficiently small number, $c_1, \ c_\delta>0$, and $K$ is a positive constant and represents the scaling invariance.
\end{proposition}
\begin{proof}
Statements (1) and (2) follow from \cite[Lemma 3.4]{JLN2025}. Statement (3) is a direct consequence of (1) and (2). 
Finally, to establish (4), we rewrite the identity \cite[(3.15)]{JLN2025}
    \[
    y  =K \frac{(\frac{2\mu}{\ga+1}-\bar U_\mu)^{\frac{1}{\mu}-1}}{\bar U_\mu^{\frac{1}{\mu}}} \Longrightarrow y  =2K y \frac{(\frac{4\mu}{\ga+1}y-2y\bar U_\mu)^{\frac{1}{\mu}-1}}{(2y\bar U_\mu)^{\frac{1}{\mu}}} \Longrightarrow \frac{1}{2K}(-\bar z_\mu)^{\frac{1}{\mu}}  = (\frac{4\mu}{\ga+1}y+\bar z_\mu)^{\frac{1}{\mu}-1}.
    \]
    This completes the proof.
\end{proof}

\begin{theorem}\label{Thm behavior of z}
 Let $\gamma\in(1,3)$ and $(z(0,x),w(0,x))$ satisfy \eqref{inital data} with $\z_n(0)-\mathtt q_n>0$. Let $(z,w)$ denote the corresponding solution to \eqref{EE z w} with initial data $(z(0,x),w(0,x))$. Then $z$ undergoes its first gradient blow-up at $(t,x)=(t_b,0)$, with
    \beqa
        z(t,x) &= \frac{\theta}{\mu} (t_b-t)^{\frac{1}{n-1}} \bar z_\mu(\frac{x}{\theta (t_b-t)^{\frac1\mu}}) + \mathcal Z(t,x)
    \eeqa
    where $\bar z_\mu$ is the self-similar solution  
    obtained in \cite{JLN2025} and $\theta =\mu \Big(\frac{\ga+1}{4}\frac{(-\z_1(0))^n}{\mathrm K}\Big)^{\frac{1}{n-1}}$. 
    Moreover, 
    \begin{align}\label{mathcal Z}
       | \mathcal Z(t,x)| \leq 
       M \theta  \left( |h(t,x)| + \sum_{i=2}^{n-1}|\z_i(0)| x^{\frac{i-1}{n}} + x^{\frac{\mathtt b}{n}}\right) (t_b-t)^{\frac{1}{n-1}} |\bar z_\mu(\frac{x}{\theta(t_b-t)^{\frac1\mu}})|
    \end{align}
    with $h$ defined in \eqref{choice of h} and 
    \begin{align*}
        h(t,x) \to 0 \qquad \text{ as } (t,x)\to (t_b,0).
    \end{align*}
\end{theorem}
\begin{proof}
    We denote $\eta^t(p) = \eta(t,p)$ and $y= \frac{x}{\theta (t_b-t)^{\frac1\mu}}$. Near $(t,x) = (t_b,0)$, by using \eqref{revised expansion of eta}, we compute
      \begin{align*}
    &\eta^t\big (\frac{\theta}{\z_1(0)\mu}  (t_b-t)^{\frac{1}{n-1}} \bar z_\mu(y(1+h))\big) \\
    =&\frac{\theta\eta_1(t)}{\z_1(0)\mu}  (t_b-t)^{\frac{1}{n-1}} \bar z_\mu(y(1+h))+\sum_{i=2}^{n-1} \eta_i(t)\left(\frac{\theta}{-\z_1(0)\mu}\right)^i  (t_b-t)^{\frac{i}{n-1}} \Big(-\bar z_\mu(y(1+h))\Big)^i \\
    &+ (\z_n(0)-\mathtt  q_n){\mathrm{K}} \left(\frac{\theta}{-\z_1(0)\mu}\right)^n (t_b-t)^{\frac{1}{\mu}} \Big(-\bar z_\mu(y(1+h))\Big)^n + O\Big(\w_1(0)(t_b-t)^{\frac{2n-1}{n-1}-\al} \big(-\bar z_\mu(y(1+h))\big)^n\Big)\\
    &+O\Big(\frac{\z_n(0)}{\z_1(0)}\eta_1(t)(t_b-t)^{\frac{1}{\mu}} \Big(-\bar z_\mu(y(1+h))\Big)^n,(t_b-t)^{\frac{n+\mathtt b}{n-1}} \Big(-\bar z_\mu(y(1+h))\Big)^{n+\mathtt b}\Big)\\
    =&\left(\frac{\theta\eta_1(t)}{-\mu\z_1(0)} (t_b-t)^{\frac{1}{n-1}}+\sum_{i=2}^{n-1}\left(\frac{\theta}{-\z_1(0)\mu}\right)^i \eta_i(t)(t_b-t)^{\frac{i}{n-1}}\Big(- \bar z_\mu(y(1+h))\Big)^{i-1}\right)\\
    & \times \Big(- \bar z_\mu(y(1+h)) + (\z_n(0)-\mathtt  q_n) \big(- \bar z_\mu(y(1+h))\big)^n \Big)+ O\Big((t_b-t)^{\frac{n+\mathtt b}{n-1}} \Big(-\bar z_\mu(y(1+h))\Big)^{n+\mathtt b}\Big)\\
       &+O\Big(\big(\w_1(0)(t_b-t)^{1-\al}+\frac{\z_n(0)}{\z_1(0)}\eta_1(t)\big)(t_b-t)^{\frac{1}{\mu}} \Big(-\bar z_\mu(y(1+h))\Big)^n\Big) \\ 
       =&\frac{4}{\ga+1}\frac{\theta\eta_1(t)}{-\z_1(0)} (t_b-t)^{\frac{1}{n-1}} y(1+h) +  \sum_{i=2}^{n-1}\frac{4\theta^i}{(\ga+1)\mu^{i-1}(-\z_1(0))^i}\eta_i(t)(t_b-t)^{\frac{i}{n-1}}\Big(y(1+h)\Big)^{\frac{i+n-1}{n}}\\
       &+O\Big(\big(\w_1(0)(t_b-t)^{1-\al}+\frac{\z_n(0)}{\z_1(0)}\eta_1(t)\big)\frac{x}{\theta}|1+h| ,(\frac{x}{\theta})^{\frac{n+\mathtt b}{n}}|1+h|^{\frac{n+\mathtt b}{n}}\Big)
    \end{align*}
    where we have used \eqref{asy eta1} in the second equality and Proposition \ref{prop bar z} with taking 
    $
    (\frac{1}{2K})^{n-1}= \z_n(0)-\mathtt  q_n,
    $
    and Proposition \ref{prop bar z} (4) in the third equality. Now, by denoting $\tilde x =x/\theta$  and using 
    \eqref{asy eta1}, we write the first term to be
    \[
       \frac{4}{\ga+1}\frac{\theta\eta_1(t)}{-\z_1(0)}(t_b-t)^{\frac{1}{n-1}} y(1+h) = \theta \tilde x (1+h) + O\Big(\w_1(0)(t_b-t)^{1-\al}\theta\tilde x|1+h|\Big).
    \]
    Similarly, from \eqref{asy eta_i}, for each $i\in\{2,\dots, n-1\}$, we obtain 
    \begin{align*}
      & \frac{4\theta^i}{(\ga+1)\mu^{i-1}(-\z_1(0))^i}\eta_i(t)(t_b-t)^{\frac{i}{n-1}}\Big(y(1+h)\Big)^{\frac{i+n-1}{n}}\\
      =& \frac{-\theta^i\z_i(0)}{\mu^{i-1}(-\z_1(0))^i}  \tilde x^{\frac{n+i-1}{n}} (1+h)^{\frac{n+i-1}{n}} + O\Big(\z_i(0)\w_1(0)(t_b-t)^{1-\al}(\tilde x |1+h|)^{\frac{n+i-1}{n}}\Big).
    \end{align*}
    Hence, 
    \begin{align*}
        &\eta^t\big (\frac{\theta}{\z_1(0)\mu}    (t_b-t)^{\frac{1}{n-1}} \bar z_\mu(y(1+h))\big) \\
        =& \theta\tilde x (1+h) + \sum_{i=2}^{n-1} \frac{-\theta^i\z_i(0)}{\mu^{i-1}(-\z_1(0))^i} \tilde x^{\frac{n+i-1}{n}} (1+h)^{\frac{n+i-1}{n}}+ O\Big(\w_1(0)(t_b-t)^{\frac{2(\ga-1)}{\ga+1}}\theta\tilde x|1+h|\Big)\\
        &+ O(\frac{\z_n(0)}{\z_1(0)}(t_b-t)\theta\tilde x|1+h|)+ O\Big(\tilde x^{\frac{n+\mathtt b}{n}}|1+h|^{\frac{n+\mathtt b}{n})}\Big)\\
        =& \theta \tilde x\Bigg( 1+h +\sum_{i=2}^{n-1}\z_i(0)\left(\frac{\theta}{-\mu\z_1(0)}\right)^{i-1}\tilde x^{\frac{i-1}{n}} (1+h)^{\frac{n+i-1}{n}}+ O\Big(\w_1(0)(t_b-t)^{1-\al}|1+h|\Big)\\
        &+ O(\frac{\z_n(0)}{\z_1(0)}(t_b-t)|1+h|) + O\Big(\tilde x^{\frac{\mathtt b}{n}}|1+h|^{\frac{n+\mathtt b}{n})}\Big)\Bigg)
    \end{align*}
    From the intermediate value theorem, for $t$ sufficiently close to $t_b$ and $x>0$ sufficiently small, there exists $h=h(t,x)$ with $|h|\le 1/2$, satisfying the estimate 
   \beqa\label{choice of h}
   |h(t,x)| \le C \left( |\z_i(0)|\tilde x^{\frac{i-1}{n}} + |\w_1(0)|(t_b-t)^{\frac{2(\ga-1)}{\ga+1}}) + |\frac{\z_n(0)}{\z_1(0)}|(t_b-t)+\tilde x^{\frac{\mathtt b}{n}}\right) 
    \eeqa
    such that 
    \be\label{IVT}
        \eta^t\big (\frac{\theta}{\z_1(0)\mu}   (t_b-t)^{\frac{1}{n-1}} \bar z_\mu(y(1+h))\big) = \theta\tilde x =x
    \ee
    and there holds 
    \beqa\label{single out barz}
        \bar z_\mu(y(1+h)) &= \bar z_\mu(y) + \int_{v=1}^{1+h} y v \pa_y\bar z_\mu(y v ) \frac{dv}{v}= \bar z_\mu(y) + O(h\bar z_\mu(y)).
    \eeqa
    Now, we use \eqref{profileID} and \eqref{eq: zeta=z0} to obtain
    \begin{align*}
        z(t,x) =  z\Big(0,(\eta^t)^{-1}(\theta\tilde x)\Big)
        =  \z_1(0)(\eta^t)^{-1}(\theta\tilde x) + \sum_{i=2}^{n-1}\z_i(0) \Big((\eta^t)^{-1}(\theta\tilde x)\Big)^i +O\Bigg(\Big((\eta^t)^{-1}(\theta\tilde x)\Big)^n\Bigg)
    \end{align*}
By using \eqref{IVT} to replace $(\eta^t)^{-1}(\theta\tilde x)$ and \eqref{single out barz} to replace $\bar z_\mu(y(1+h))$, we obtain
    \begin{align*}
        &\left| z(t,x) - \frac{\theta}{\mu}  (t_b-t)^{\frac{1}{n-1}} \bar z_\mu(\frac{ x}{\theta(t_b-t)^{\frac1\mu}}) \right|\\
        &\lesssim \left|\frac{\theta}{\mu}(t_b-t)^{\frac{1}{n-1}}\bar z_\mu(\frac{x}{\theta(t_b-t)^{\frac1\mu}})\right| \left( |h| + \left|\sum_{i=2}^{n-1}\frac{\z_i(0)}{\z_1(0)} \Big((\eta^t)^{-1}(\theta\tilde x)\Big)^{i-1}\right| +\Bigg|O\left(\Big((\eta^t)^{-1}(\theta\tilde x)\Big)^{n-1}\right)\Bigg|\right).
    \end{align*}
    From Lemma \ref{lemma remainder}, we have $p^{n}\lesssim \eta(t,p)$ for sufficiently small $p$. 
    Therefore, $(\eta^t)^{-1}(\theta\tilde x) \leq (\theta\tilde x)^{\frac{1}{n}}$. Consequently,
    \[
        \left| z(t,x) - \frac{\theta}{\mu}  (t_b-t)^{\frac{1}{n-1}} \bar z_\mu(\frac{ x}{\theta(t_b-t)^{\frac1\mu}}) \right| \lesssim \left|\frac{\theta}{\mu}(t_b-t)^{\frac{1}{n-1}}\bar z_\mu(\frac{x}{\theta(t_b-t)^{\frac1\mu}})\right| \left( |h| + \sum_{i=2}^{n-1}\z_i(0) x^{\frac{i-1}{n}} + x^{\frac{\mathtt b}{n}}\right).
    \]
    This completes the proof.
\end{proof}

\section*{Acknowledgments}
JJ was supported in part by the NSF grants DMS-2306910 and DMS-2605589 and by the Simons Fellowship (Record ID: SFI-MPS-SFM-00021475). 

\section*{Disclaimer on the use of ChatGPT} 
The authors used ChatGPT 6.1 Sol to check the proofs and improve the exposition. The weight used in \eqref{AB} and the system \eqref{ode varrho} were suggested by ChatGPT for simultaneous estimates of two characteristics. Building on the suggestions, the authors developed subsequent systems and analysis of Section 5. The authors have reviewed all AI-suggested contents and finalized the manuscript themselves. They take full responsibility for the content of the manuscript.

\end{document}